\documentclass[11pt,reqno]{amsart}

\usepackage[T1]{fontenc}
\usepackage{lmodern}
\usepackage[a4paper,margin=32mm]{geometry}
\usepackage{amsmath,amssymb,mathtools}
\usepackage{microtype}
\usepackage[hidelinks]{hyperref}

\usepackage{tikz}
\usetikzlibrary{arrows.meta,calc}

\newtheorem{theorem}{Theorem}[section]
\newtheorem{proposition}[theorem]{Proposition}
\newtheorem{corollary}[theorem]{Corollary}
\newtheorem{lemma}[theorem]{Lemma}
\theoremstyle{remark}
\newtheorem{remark}[theorem]{Remark}
\numberwithin{equation}{section}

\newcommand{\R}{\mathbb R}
\newcommand{\PP}{\mathbb P}
\newcommand{\EE}{\mathbb E}
\newcommand{\Var}{\operatorname{Var}}
\newcommand{\conv}{\operatorname{conv}}
\newcommand{\dK}{d_{\mathrm{Kol}}}
\newcommand{\ind}{\mathbf 1}
\newcommand{\dd}{\mathrm d}
\newcommand{\norm}[1]{\lVert #1\rVert}
\newcommand{\abs}[1]{\lvert #1\rvert}

\title[Berry--Esseen bounds for random polygons]{Uniform Berry--Esseen bounds for random polygons}

\author{Christoph Th\"ale}
\address{Faculty of Mathematics, Ruhr University Bochum,
	44780 Bochum, Germany}
\email{christoph.thaele@rub.de}



\date{}

\begin{document}
	
\begin{abstract}
	Let $P$ be the convex hull of either a homogeneous Poisson process
	or a sample of independent and uniformly distributed points in a planar convex
	body $K$, and let $N$ and $A$ denote its number of vertices and missed area,
	respectively. We establish Berry--Esseen bounds of order
	$(\mathbb{E}N)^{-1/2}$ for both functionals, uniformly over all planar convex
	bodies. This removes the squared logarithmic factor in the
	Berry--Esseen bounds established by Pardon for the
	Poisson model and yields the optimal rate for the
	number of vertices in both models.
	The proof combines affine-geometric estimates for caps
	with a second-order Poincar\'e inequality and
	a quantitative depoissonization argument.
\end{abstract}
	
	\maketitle
	\pagestyle{plain}

\section{Introduction}\label{sec:introduction}

Let $K\subset\R^2$ be a convex body and, for $\lambda>0$,
let $\eta_\lambda$ be a Poisson process on $K$ whose
intensity measure is $\lambda$ times Lebesgue measure
restricted to $K$. We write $P_\lambda=\conv\eta_\lambda$ for
its convex hull and consider the number of vertices
$N_\lambda=N(P_\lambda)$ and the missed area
$A_\lambda=A(P_\lambda)=\abs{K\setminus P_\lambda}$.
For a measurable set $B\subset\R^2$, we write $\abs{B}$ for its area. We adopt the conventions
$\conv\varnothing=\varnothing$ and $N(\varnothing)=0$.

For real-valued random variables $X$ and $Y$, their
Kolmogorov distance is defined by
$\dK(X,Y)=\sup_{t\in\R}\abs{\PP(X\le t)-\PP(Y\le t)}$.
Throughout, $Z$ denotes a standard Gaussian random
variable. The following Berry--Esseen bound is our main result.

\begin{theorem}\label{thm:main}
	There are absolute constants $C,V_0\in(0,\infty)$
	such that, for every convex body $K\subset\R^2$,
	every $\lambda>0$ with $\lambda\abs K\ge V_0$
	and either choice $F_\lambda=N_\lambda$ or
	$F_\lambda=A_\lambda$,
	\begin{equation}\label{eq:main}
		\dK\left(
		\frac{F_\lambda-\EE F_\lambda}
		{\sqrt{\Var F_\lambda}},Z\right)
		\le \frac{C}{\sqrt{\EE N_\lambda}}.
	\end{equation}
\end{theorem}

The result extends to the binomial model. Let $\xi_1,\ldots,\xi_n$ be
independent random points uniformly distributed in $K$, and write
$P_n^{\mathrm b}=\conv\{\xi_1,\ldots,\xi_n\}$,
$N_n^{\mathrm b}=N(P_n^{\mathrm b})$ and
$A_n^{\mathrm b}=A(P_n^{\mathrm b})$.

\begin{corollary}\label{cor:binomial}
	There exist absolute constants $C\in(0,\infty)$ and $n_0\in\mathbb N$
	such that, for every convex body $K\subset\R^2$, every $n\ge n_0$ and
	either choice $F_n^{\mathrm b}=N_n^{\mathrm b}$ or
	$F_n^{\mathrm b}=A_n^{\mathrm b}$,
	\begin{equation*}
		\dK\left(\frac{F_n^{\mathrm b}-\EE F_n^{\mathrm b}}
		{\sqrt{\Var F_n^{\mathrm b}}},Z\right)
		\le \frac{C}{\sqrt{\EE N_n^{\mathrm b}}}.
	\end{equation*}
\end{corollary}

\begin{figure}[t]
	\centering
	\begin{tikzpicture}[scale=0.95,
		line join=round,line cap=round,
		every node/.style={font=\small}]
		
		\begin{scope}
			\draw[thick] (0,0) ellipse (1.6 and 2.2);
			\draw[fill=gray!22,line width=0.65pt]
			(-1.0956,-1.5498) -- (-0.1955,-2.1049) -- (0.2909,-2.0997) -- (0.5001,-2.0409) --
			(0.9001,-1.7134) -- (1.1236,-1.5171) -- (1.4273,-0.8741) -- (1.5361,-0.1823) --
			(1.5367,0.4908) -- (1.2534,1.0939) -- (1.0553,1.3563) -- (0.5212,2.0047) --
			(-0.2077,2.1665) -- (-0.7809,1.9186) -- (-1.0343,1.5691) -- (-1.1322,1.4285) --
			(-1.2957,0.9931) -- (-1.5204,0.2429) -- (-1.5606,-0.2010) -- (-1.4134,-0.9619) -- cycle;
		\end{scope}
		
		\begin{scope}[xshift=5.2cm]
			\draw[thick]
			(0,2.2) -- (1.5,1.2) -- (1.2,-1.8) --
			(-0.3,-2.3) -- (-1.7,-0.8) -- (-1.4,1.5) -- cycle;
			\draw[fill=gray!22,line width=0.65pt]
			(-0.5153,-2.0556) -- (-0.1431,-2.2273) -- (0.8201,-1.7854) -- (0.9811,-1.6539) --
			(1.1998,-1.4673) -- (1.2168,-1.3323) -- (1.4002,0.2617) -- (1.4600,0.9476) --
			(1.2089,1.3863) -- (0.0265,2.1573) -- (-0.7382,1.8202) -- (-1.2682,1.5369) --
			(-1.3433,1.4648) -- (-1.4735,0.8751) -- (-1.6379,-0.8518) -- (-1.1778,-1.3524) -- cycle;
			\foreach \P in {(0,2.2),(1.5,1.2),(1.2,-1.8),
				(-0.3,-2.3),(-1.7,-0.8),(-1.4,1.5)}
			\fill[black] \P circle[radius=1.5pt];
		\end{scope}
		
		\begin{scope}[xshift=10.9cm, yscale=2.2, xscale=1.9]
			
			\coordinate (p0) at (1,0);
			\coordinate (p1) at (0.5,0.75);
			\coordinate (p2) at (0.333333,0.888889);
			\coordinate (p3) at (0.25,0.9375);
			\coordinate (p4) at (0.2,0.96);
			\coordinate (p5) at (0.166667,0.972222);
			\coordinate (p6) at (0.142857,0.979592);
			\coordinate (p7) at (0.125,0.984375);
			\coordinate (p8) at (0.111111,0.987654);
			
			\coordinate (q8) at (0.111111,-0.987654);
			\coordinate (q7) at (0.125,-0.984375);
			\coordinate (q6) at (0.142857,-0.979592);
			\coordinate (q5) at (0.166667,-0.972222);
			\coordinate (q4) at (0.2,-0.96);
			\coordinate (q3) at (0.25,-0.9375);
			\coordinate (q2) at (0.333333,-0.888889);
			\coordinate (q1) at (0.5,-0.75);
			\coordinate (q0) at (1,0);
			
			\coordinate (mp0) at (-1,0);
			\coordinate (mp1) at (-0.5,0.75);
			\coordinate (mp2) at (-0.333333,0.888889);
			\coordinate (mp3) at (-0.25,0.9375);
			\coordinate (mp4) at (-0.2,0.96);
			\coordinate (mp5) at (-0.166667,0.972222);
			\coordinate (mp6) at (-0.142857,0.979592);
			\coordinate (mp7) at (-0.125,0.984375);
			\coordinate (mp8) at (-0.111111,0.987654);
			
			\coordinate (mq8) at (-0.111111,-0.987654);
			\coordinate (mq7) at (-0.125,-0.984375);
			\coordinate (mq6) at (-0.142857,-0.979592);
			\coordinate (mq5) at (-0.166667,-0.972222);
			\coordinate (mq4) at (-0.2,-0.96);
			\coordinate (mq3) at (-0.25,-0.9375);
			\coordinate (mq2) at (-0.333333,-0.888889);
			\coordinate (mq1) at (-0.5,-0.75);
			\coordinate (mq0) at (-1,0);
			
			\coordinate (top) at (0,1);
			\coordinate (bot) at (0,-1);
			
			\draw[thick]
			(mp0) -- (mp1) -- (mp2) -- (mp3) -- (mp4) -- (mp5) -- (mp6) -- (mp7) -- (mp8) -- (top)
			-- (p8) -- (p7) -- (p6) -- (p5) -- (p4) -- (p3) -- (p2) -- (p1) -- (p0)
			-- (q1) -- (q2) -- (q3) -- (q4) -- (q5) -- (q6) -- (q7) -- (q8) -- (bot)
			-- (mq8) -- (mq7) -- (mq6) -- (mq5) -- (mq4) -- (mq3) -- (mq2) -- (mq1) -- cycle;
			
			\draw[fill=gray!22,line width=0.65pt]
			(-0.8100,0.3310) -- (-0.5270,0.6600) -- (-0.1720,0.9490) --
			(0.1420,0.9760) -- (0.7280,0.4410) -- (0.8730,0.1300) --
			(0.7860,-0.3060) -- (0.3120,-0.8950) -- (0.0830,-0.9830) --
			(-0.1180,-0.9810) -- (-0.4680,-0.7780) -- (-0.7780,-0.3650) -- cycle;
			
			\foreach \P in {mp0,mp1,mp2,mp3,mp4,mp5,mp6,mp7,mp8,
				p8,p7,p6,p5,p4,p3,p2,p1,p0,
				q1,q2,q3,q4,q5,q6,q7,q8,
				mq8,mq7,mq6,mq5,mq4,mq3,mq2,mq1}
			\fill (\P) circle (0.55pt);
			
			
			\draw[line width=1.75pt]
			(mp5) -- (mp6) -- (mp7) -- (mp8) -- (top) -- (p8) -- (p7) -- (p6) -- (p5);
			
			\draw[line width=1.75pt]
			(q5) -- (q6) -- (q7) -- (q8) -- (bot) -- (mq8) -- (mq7) -- (mq6) -- (mq5);
			\end{scope}
		
	\end{tikzpicture}
	\caption{Convex hulls of $200$ independent uniform points in
		three different planar convex bodies: a smooth body (left), a polygon (middle)
		and an almost polygonal body (right) associated with the sequence
		$a_j=1/(j+1)$ in the construction of~\cite{SchuettWerner1992}.}
	\label{fig:intro-bodies}
\end{figure}
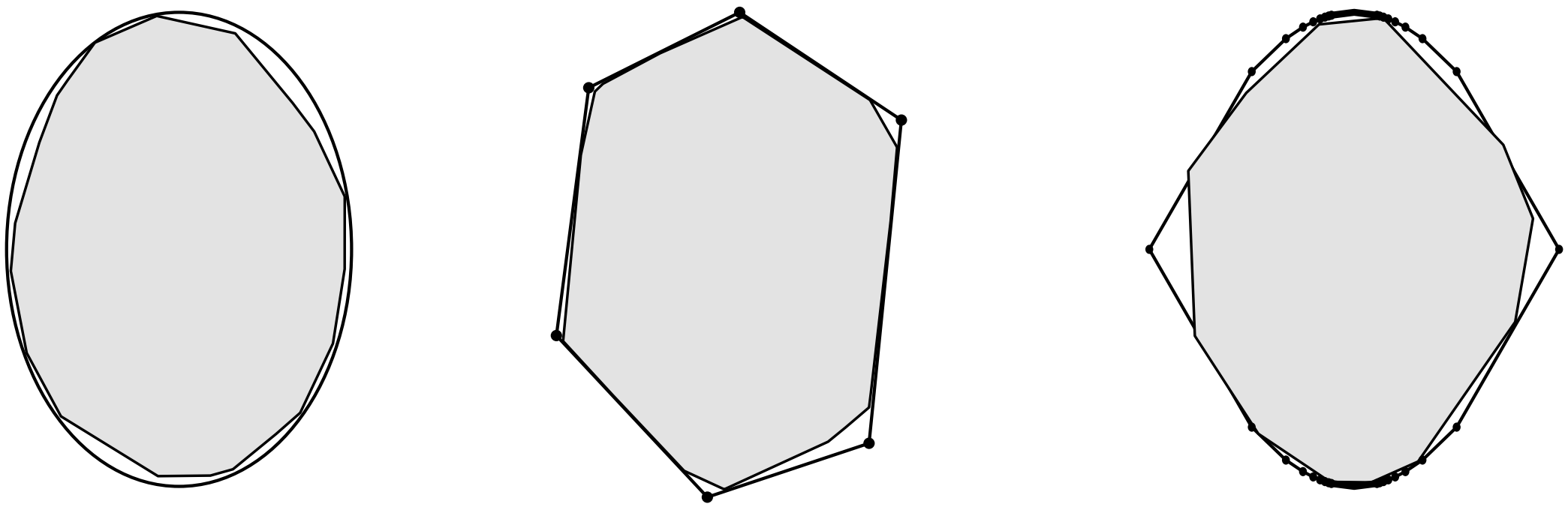

The asymptotic study of random polygons dates back to the seminal papers
of R\'enyi and Sulanke~\cite{RenyiSulanke1963,RenyiSulanke1964},
which uncovered a dependence of the asymptotic
behaviour of random polygons on the geometry of the underlying
convex body. For a fixed convex body $K\subset\R^2$ with
$C^2$-boundary and everywhere positive curvature,
$\EE N_\lambda$ grows like a constant times $\lambda^{1/3}$
as $\lambda\to\infty$, see the left panel of Figure \ref{fig:intro-bodies}.
If, on the other hand, $K$ is a polygon,
then $\EE N_\lambda$ grows only like a multiple of $\log\lambda$, see the middle panel of Figure \ref{fig:intro-bodies}.
The corresponding orders for the expected missed area
$\EE A_\lambda$ are $\lambda^{-2/3}$ and
$\lambda^{-1}\log\lambda$, respectively.
These two classes of convex bodies represent the extremal
cases in the sense that
\[
c\log(\lambda\abs K)
\le \EE N_\lambda
\le C(\lambda\abs K)^{1/3}
\]
with absolute constants $c,C\in(0,\infty)$, whenever
$\lambda\abs K$ is sufficiently large,
see~\cite{BaranyLarman1988,Pardon2011}.

While much of the early work on random polygons was concerned
with expectations, the first central limit theorems appeared
considerably later. In~\cite{Groeneboom1988}, central limit
theorems for the number of vertices were obtained when the
underlying convex body is a disc or a polygon. Corresponding
results for the area were established
in~\cite{CaboGroeneboom1994,Hsing1994}, see
also~\cite{Groeneboom2012} for a joint central limit theorem
in the polygonal case and a correction of earlier variance asymptotics.
The problem was subsequently studied in arbitrary space dimensions.
For convex bodies in $\R^d$ with $C^2$-boundary and everywhere
positive Gaussian curvature, central limit theorems for the
volume and the components of the face vector were proved
in~\cite{Reitzner2005}, see also~\cite{Vu2006} for the
binomial model. The rates of normal convergence were later
improved in~\cite[Theorem~5.5]{LachiezeReySchulteYukich2019},
where a stabilisation approach combined with the
Malliavin--Stein method implied Berry--Esseen bounds of order
$\lambda^{-(d-1)/(2(d+1))}$ for all nontrivial intrinsic volumes and face numbers,
in both the Poisson and the binomial models. In dimension two this gives a rate of order
$\lambda^{-1/6}$ for both functionals considered here.

The combination of Stein's method for normal approximation with geometric estimates
for floating bodies has also been used
in~\cite{ThaleTurchiWespi2018} to derive quantitative central
limit theorems for intrinsic volumes of random polytopes.
Related results for random polytopes generated by points
on the boundary of convex bodies were obtained
in~\cite{Thale2018,TurchiWespi2018}.
These methods have subsequently been extended to weighted
random polytopes and random polytopes in non-Euclidean
geometries~\cite{BesauThale2020,BesauRosenThale2021},
as well as to random disc-polygons
in~\cite{FodorPapvari2026}.
In all these works, smoothness and curvature assumptions
on the underlying convex body are used to control the
difference operators. The present paper continues this
line of research by developing the corresponding estimates
for arbitrary planar convex bodies.

For a fixed polytopal container in $\R^d$, the expected
number of vertices is of order $(\log\lambda)^{d-1}$,
see~\cite{BaranyBuchta1993}.
Central limit theorems for the volume and the components
of the face vector were derived
in~\cite{BaranyReitznerPoisson2010}, with Berry--Esseen
bounds of order $(\log\lambda)^{-(d-1)/2+o(1)}$,
where the $o(1)$ in the exponent accounts for additional
double-logarithmic factors.
For planar polygons, the bounds obtained in the proof
in~\cite[Sections~7 and~8]{BaranyReitznerPoisson2010} are of order
$(\log\log\lambda)^{60}/\sqrt{\log\lambda}$ for the number of vertices
and $(\log\log\lambda)^{15}/\sqrt{\log\lambda}$ for the area.
The additional double-logarithmic factor was removed for the
number of vertices of random polygons in a fixed polygon
in~\cite{GusakovaReitznerThale2023}. The proof in that paper exploits the polygonal structure
of the container by decomposing the boundary of the random
polygon into random convex chains and relies on the exact
moment formulas from~\cite{Buchta2012} and the Berry--Esseen
bounds for individual chains developed in~\cite{GusakovaThale2021}.

Central limit theorems for $N_\lambda$ and $A_\lambda$
were established in~\cite{Pardon2011}, uniformly over
all planar convex bodies and without any regularity
assumptions on their boundaries.
More precisely, in the notation of
Theorem~\ref{thm:main}, it was shown there that
\[
\dK\left(\frac{F_\lambda-\EE F_\lambda}{\sqrt{\Var F_\lambda}},Z\right)
\le C\frac{(\log\EE N_\lambda)^2}{\sqrt{\EE N_\lambda}},
\qquad F_\lambda\in\{N_\lambda,A_\lambda\},
\]
with an absolute constant $C\in(0,\infty)$ whenever
$\lambda\abs K$ is sufficiently large.
Qualitative central limit theorems for the binomial model were obtained by a depoissonization argument
in~\cite{Pardon2012}.
Another feature of the planar setting is the
uniform comparison
\[
\EE N_\lambda\asymp\Var N_\lambda
\asymp\lambda\EE A_\lambda\asymp\lambda^2\Var A_\lambda.
\]
This result was established in~\cite{Pardon2011},
see also~\cite{Pardon2012}.
The lower variance bounds are due to~\cite{BaranyReitzner2010}.
For an alternative approach to variance bounds
in the planar case, see~\cite{BaranySteiger2013}.
Here, the symbol $\asymp$ indicates that the ratio of the two quantities
is bounded from above and below by positive absolute
constants whenever $\lambda\abs K$ is sufficiently large.

Theorem~\ref{thm:main} removes the squared logarithmic factor
from the normal approximation bound in~\cite{Pardon2011}
while retaining its uniformity over all planar convex bodies.
For fixed containers with $C^2$-boundary and everywhere positive
curvature it recovers the rate of order $\lambda^{-1/6}$
for both functionals. For polygonal containers it yields a bound
of order $(\log\lambda)^{-1/2}$ for both the number of vertices
and the missed area, thus recovering by a different approach the result
of~\cite{GusakovaReitznerThale2023} for the vertex count and
improving the rate for the area in~\cite{Pardon2011}.
In contrast to the earlier results for fixed smooth or polygonal
containers, the constant in~\eqref{eq:main} is independent of $K$.
Corollary~\ref{cor:binomial} gives the analogous uniform bound for a fixed
number $n$ of points.

The order of the Berry--Esseen bounds for the number of vertices in Theorem \ref{thm:main} and Corollary \ref{cor:binomial}
cannot be improved further. Indeed, since $N_\lambda$ is integer-valued,
the argument in~\cite[Section~6]{Englund1981} gives a lower
bound of order $(\Var N_\lambda)^{-1/2}$,
see also~\cite{GusakovaReitznerThale2023}.
Together with $\Var N_\lambda\asymp\EE N_\lambda$ and
Theorem~\ref{thm:main}, this yields the two-sided estimate
\begin{equation}\label{eq:optimal-rate}
	\dK\left(
	\frac{N_\lambda-\EE N_\lambda}{\sqrt{\Var N_\lambda}},Z
	\right)
	\asymp \frac{1}{\sqrt{\EE N_\lambda}},
\end{equation}
uniformly over all planar convex bodies $K$ whenever
$\lambda\abs K$ is sufficiently large.
The analogous assertion holds in the binomial model by
Corollary~\ref{cor:binomial} and the comparison
$\Var N_n^{\mathrm b}\asymp\EE N_n^{\mathrm b}$
from~\cite[Corollary~1.4]{Pardon2012}.
Combining~\eqref{eq:optimal-rate} with the classical
expectation bounds from~\cite{BaranyLarman1988,Pardon2011}
and the asymptotics for smooth and polygonal containers
from~\cite{RenyiSulanke1963,RenyiSulanke1964},
we obtain, writing $\widetilde N_\lambda(K)$ for the
standardised vertex count in $K$,
\begin{align*}
	\inf_{\substack{K\subset\R^2\text{ convex body}\\ \abs K=1}}
	\dK(\widetilde N_\lambda(K),Z)
	&\asymp\lambda^{-1/6},\\
	\sup_{\substack{K\subset\R^2\text{ convex body}\\ \abs K=1}}
	\dK(\widetilde N_\lambda(K),Z)
	&\asymp(\log\lambda)^{-1/2},
\end{align*}
as $\lambda\to\infty$.
The first rate is realised by any fixed convex body
of area one with $C^2$-boundary and everywhere positive
curvature, and the second by any fixed polygon of area one.
The corresponding statements in the binomial model hold
with $n$ in place of $\lambda$.
Between these two extremal regimes, a variety of intermediate
rates can be realised by the almost polygonal convex bodies
introduced in~\cite{SchuettWerner1992}, see the right panel
of Figure~\ref{fig:intro-bodies}.
The floating body asymptotics of these bodies were recently
studied in terms of fractal strings in~\cite{ThaleWinter2026}.
In view of~\eqref{eq:optimal-rate}, the resulting estimates
for the expected number of vertices determine the exact
order of the Kolmogorov distance.
For example, for every $\beta\in(0,1/3)$ and every
$\gamma\in\R$ there exists an almost polygonal convex body
$K$ such that
\[
\EE N_\lambda\asymp
\lambda^\beta(\log\lambda)^{-\gamma},
\qquad \lambda\to\infty.
\]
There are also examples with
$\EE N_\lambda\asymp(\log\lambda)^{1+\beta}$ for any
$\beta>0$ and examples with
$\EE N_\lambda\asymp\lambda^{1/3}(\log\lambda)^{-\gamma}$
for any $\gamma>0$,
see~\cite[Examples~4.2--4.4 and Section~5]{ThaleWinter2026}.
The constants implicit in these comparisons may depend
on the fixed body $K$.
Although the expectation estimates in~\cite{ThaleWinter2026}
are formulated for the binomial model, they carry over
to the Poisson model by~\cite[Lemma~3.2]{Pardon2012}, after rescaling the container to area one and changing the intensity accordingly.
The extension to real intensities follows from monotonicity of the expected
missed area and the Mecke identity $\EE N_\lambda=\lambda\EE A_\lambda$.
Thus, the corresponding orders of the Kolmogorov distance
for the standardised vertex count are
\[
\lambda^{-\beta/2}(\log\lambda)^{\gamma/2},
\qquad
(\log\lambda)^{-(1+\beta)/2}
\qquad\text{and}\qquad
\lambda^{-1/6}(\log\lambda)^{\gamma/2},
\]
respectively. For the standardised missed area, these
expressions provide upper bounds,
and the corresponding results in the binomial model follow
from Corollary~\ref{cor:binomial}.

More generally, the realisation theorem
in~\cite{ThaleWinter2026}, together with~\eqref{eq:optimal-rate},
allows one to construct convex bodies with prescribed
orders of normal approximation within the range covered
by that theorem.
In particular, since the logarithmic factor in the earlier bounds is removed, slowly varying corrections to the leading power law become visible in the rate.
There are even convex bodies for which
$\log\EE N_\lambda/\log\lambda$ does not converge,
see~\cite[Example~4.5]{ThaleWinter2026}.
For such bodies, the Kolmogorov distance does not have
a definite polynomial decay exponent either.

The restriction to dimension two deserves some explanation.
Although central limit theorems for smooth and polytopal
containers are available in arbitrary dimension, to the best
of our knowledge a general central limit theorem without regularity
assumptions on the underlying convex body remains open in dimensions $d\ge3$.
The difficulties are already apparent for products of
Euclidean balls, for which a detailed analysis of the
expected face numbers is available
from~\cite{BesauGusakovaThale2024}.
We use the affine-invariant measure on the space of
directions introduced in~\cite{Pardon2011}.
In the plane, the cyclic ordering of the supporting
directions allows us to decompose the boundary of a
random polygon into local contributions and to control
the intersections of the associated caps.
Our proof relies essentially on this ordering and
does not directly extend to higher dimensions.

The new ingredient in our proof is to combine this
planar cap geometry with the second-order Poincar\'e
inequalities on the Poisson space originally developed in~\cite{LastPeccatiSchulte2016},
in the refined form given in~\cite{TrauthweinYukich2026}.
Rather than using the geometric estimates to establish
mixing properties of the local contributions, as
in~\cite{Pardon2011}, we use them to control
the first- and second-order difference operators of
the two functionals.
The exponential decay of the overlap between caps
then allows us to sum the resulting estimates without
introducing a logarithmic loss in the rate of convergence. The passage to the binomial model is
based on the quantitative estimates in the proofs of the depoissonization
results in~\cite{Pardon2012}, together with the transference lemma~\cite[Lemma~3.2]{BaranyReitznerPoisson2010}.

\section{Preliminaries}\label{sec:preliminaries}

We collect the geometric estimates from~\cite{Pardon2011} that enter the proof
and describe the angular decomposition of the two functionals we consider in Theorem \ref{thm:main}. In contrast to \cite{Pardon2011} we parametrise
directions by outer unit normals rather than by oriented tangent lines. The
two parametrisations only differ by a fixed rotation and give the same estimates.

By scaling, it suffices to prove Theorem~\ref{thm:main} for $\lambda=1$.
Indeed, the image of $\eta_\lambda$ under the map $x\mapsto\sqrt{\lambda}\,x$
is a homogeneous Poisson process of unit intensity in $\sqrt{\lambda}K$, which has
area $\lambda\abs K$. This transformation preserves the number of vertices and
multiplies the missed area by $\lambda$. Thus the distributions of the centred and standardised functionals, as well as the expected number of vertices, remain unchanged.

In this section and in Section~\ref{sec:proof} below, $\eta$ will be a Poisson
process of unit intensity in a convex body $K\subset\R^2$ of area $V=\abs K$. We write
$P=\conv\eta$, $N=N(P)$ and $A=A(P)$. The symbols $c$ and $C$ denote positive
and finite absolute constants whose values may change from one occurrence to another.
Subscripts indicate dependence on additional parameters. For positive quantities $a$ and
$b$, we write $a\asymp b$ if $cb\le a\le Cb$ for absolute constants $c,C>0$.
Throughout, we assume that $V\ge2$ and impose a larger absolute lower bound on
$V$ whenever necessary.

\subsection{Notation and basic facts}\label{subsec:caps}

\begin{figure}[t]
	\centering
	\begin{tikzpicture}[
		>=Latex,
		line cap=round,
		line join=round,
		every node/.style={font=\small},
		caplabel/.style={inner sep=2pt},
		normal/.style={->,semithick},
		leader/.style={->,thin},
		chord/.style={semithick}
		]
		\begin{scope}
			\coordinate (a) at (-0.425221,1.667943);
			\coordinate (b) at (2.141454,0.389576);
			\coordinate (x) at ($(a)!0.5!(b)$);
			\begin{scope}
				\clip (0,0) ellipse [x radius=2.2,y radius=1.7];
				\fill[black!18]
				($(a)!-2!(b)$) -- ($(a)!3!(b)$) --
				($(a)!3!(b)+(5,5)$) -- ($(a)!-2!(b)+(5,5)$) -- cycle;
			\end{scope}
			\draw[thick] (0,0) ellipse [x radius=2.2,y radius=1.7];
			\draw[chord] (a) -- (b);
			\fill (x) circle (1.4pt);
			\draw[normal] (x) -- ($(x)!1.12cm!90:(b)$)
			node[anchor=west,caplabel] {$u_\theta$};
			\node[below left=2pt] at (x) {$x$};
			\coordinate (da) at ($(a)!0.65cm!-90:(b)$);
			\coordinate (db) at ($(b)+(da)-(a)$);
			\draw[thin] ($(a)!0.09cm!-90:(b)$) -- ($(a)!0.75cm!-90:(b)$);
			\draw[thin] ($(b)!0.09cm!90:(a)$) -- ($(b)!0.75cm!90:(a)$);
			\draw[<->,thin] (da) -- (db)
			node[midway,below=4pt,caplabel] {$\ell(\theta)$};
			\node at (-0.9,-0.8) {$K$};
			\node[caplabel] (cap) at (-0.5,2.25) {$C(x,\theta)=C(1,\theta)$};
			\draw[leader] (cap.south) -- (0.2,1.51);
		\end{scope}
		
		\begin{scope}[xshift=7.3cm]
			\coordinate (a1) at (-1.526820,1.223942);
			\coordinate (a2) at ( 1.526820,1.223942);
			\coordinate (b1) at (-2.141454,0.389576);
			\coordinate (b2) at ( 0.425221,1.667943);
			\begin{scope}
				\clip (0,0) ellipse [x radius=2.2,y radius=1.7];
				\fill[black!18] (-3,1.223942) rectangle (3,3);
				\fill[black!18]
				($(b1)!-2!(b2)$) -- ($(b1)!3!(b2)$) --
				($(b1)!3!(b2)+(-3,6)$) --
				($(b1)!-2!(b2)+(-3,6)$) -- cycle;
				\begin{scope}
					\clip (-3,1.223942) rectangle (3,3);
					\fill[black!40]
					($(b1)!-2!(b2)$) -- ($(b1)!3!(b2)$) --
					($(b1)!3!(b2)+(-3,6)$) --
					($(b1)!-2!(b2)+(-3,6)$) -- cycle;
				\end{scope}
			\end{scope}
			\draw[thick] (0,0) ellipse [x radius=2.2,y radius=1.7];
			\draw[chord] (a1) -- (a2);
			\draw[chord] (b1) -- (b2);
			\draw[normal] ($(a1)!0.70!(a2)$) -- ++(0,0.83)
			node[above,caplabel] {$u_\alpha$};
			\coordinate (nb) at ($(b1)!0.18!(b2)$);
			\draw[normal] (nb) -- ($(nb)!1.1cm!90:(b2)$)
			node[above left,caplabel] {$u_\beta$};
			\node[caplabel] (ca) at (2.1,2.04) {$C(1,\alpha)$};
			\draw[leader] (ca.south west) -- (1.12,1.34);
			\node[caplabel] (cb) at (-3.05,0.05) {$C(1,\beta)$};
			\draw[leader] (cb.north east) -- (-1.88,0.63);
			\node[caplabel] (overlap) at (-0.72,2.2) {$\frac12$};
			\draw[leader] (overlap.south) -- (-0.7,1.43);
			\node at (-0.9,-0.8) {$K$};
		\end{scope}
	\end{tikzpicture}
	\caption{Left: The cap $C(x,\theta)$ of $K$ cut off by the line through
		$x$ with outer normal $u_\theta$, chosen here to have area one. Its
		cutting chord has length $\ell(\theta)$. Right: Two caps of unit area
		$C(1,\alpha)$ and $C(1,\beta)$ with intersection area $1/2$.}
	\label{fig:caps}
\end{figure}
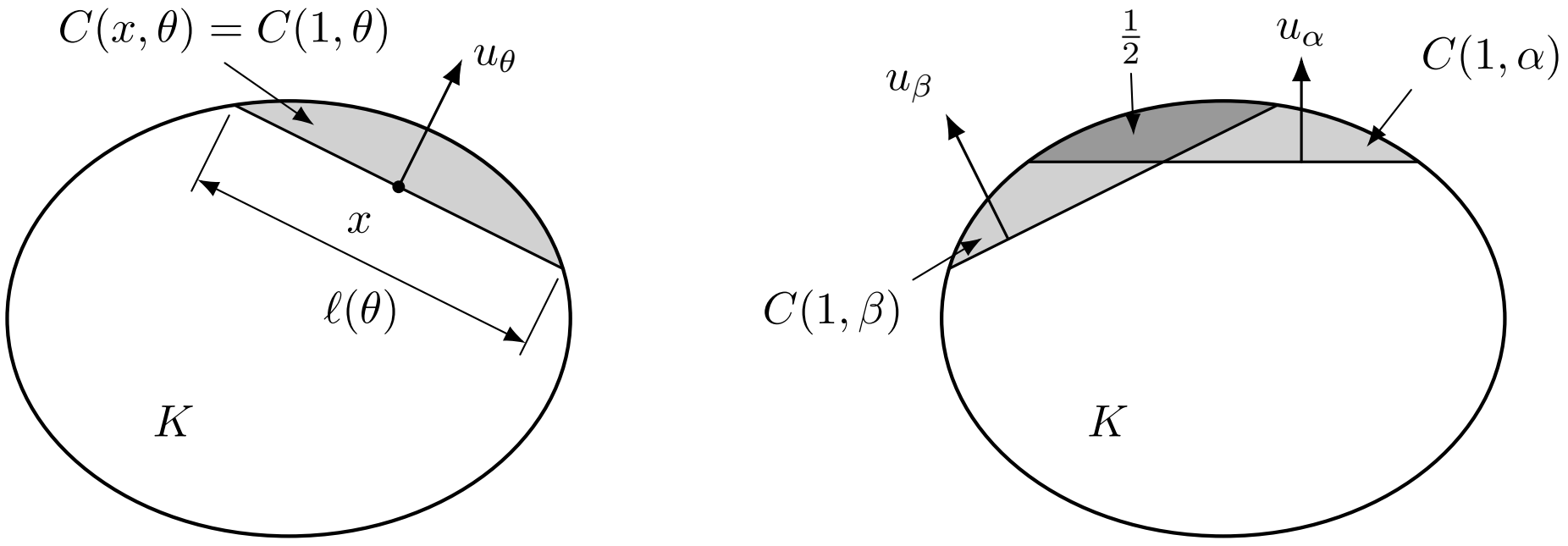

We identify the unit circle $S^1$ with $\R/(2\pi\mathbb Z)$ and put
$u_\theta=(\cos\theta,\sin\theta)$ for $\theta\in\R$. For $x\in K$ and $\theta\in S^1$, define
\begin{equation}\label{eq:cap-definition}
	C(x,\theta)=\{z\in K:\langle z,u_\theta\rangle\ge\langle x,u_\theta\rangle\},
	\qquad a_\theta(x)=\abs{C(x,\theta)},
\end{equation}
see the left panel of Figure \ref{fig:caps}.
Thus $a_\theta(x)$ is the area of the cap of $K$ cut off
by the line through $x$ with outer normal $u_\theta$. For $0<r<V$, we also write $C(r,\theta)$ for the cap
of area $r$ in direction $\theta$. The cutting line is uniquely determined, since for a fixed
normal direction the cap area varies continuously and
strictly monotonically as the line moves through the
interior of $K$. For the endpoint values, we let $C(0,\theta)$ be the
exposed face of $K$ with outer normal $u_\theta$
and set $C(V,\theta)=K$.

For every $\theta\in S^1$ and every nonnegative measurable function
$g:[0,V]\to[0,\infty]$, we have
\begin{equation}\label{eq:cap-integration}
	\int_K g(a_\theta(x))\,\dd x=\int_0^V g(r)\,\dd r.
\end{equation}
By~\eqref{eq:cap-definition}, $\{x\in K:a_\theta(x)\le r\}=C(r,\theta)$ for $r\in[0,V]$. Since this
set has area $r$, the image of Lebesgue measure on $K$ under $a_\theta$ is
Lebesgue measure on $[0,V]$.

For a nonempty compact convex set $Q\subset K$, let
$h_Q(\theta)=\max_{x\in Q}\langle x,u_\theta\rangle$ be its support function.
If $Q$ is a polygon with nonempty interior, the supporting point in direction
$\theta$ is unique unless $\theta$ is the direction of an outer normal to a
side of $Q$.

A measurable subset of $K$ of area $r\in[0,V]$ contains no point of $\eta$ with
probability $e^{-r}$. Moreover, by~\eqref{eq:cap-integration} and the mapping
theorem for Poisson processes \cite[Theorem~5.1]{LastPenrose2017}, the point set $\{a_\theta(p):p\in\eta\}$ is a
Poisson process of unit intensity on the interval $[0,V]$ for every fixed direction
$\theta$.

Let $\mathcal N_K$ denote the space of finite subsets of $K$, equipped with
the $\sigma$-field generated by the counting maps $\zeta\mapsto\#(\zeta\cap
B)$ for Borel sets $B\subseteq K$. For a measurable functional $H:\mathcal
N_K\to\R$, we define its first- and second-order difference operators by
\[
D_xH(\zeta)=H(\zeta\cup\{x\})-H(\zeta),
\qquad D^2_{x,y}H(\zeta)=D_y(D_xH)(\zeta),
\]
for $\zeta\in\mathcal N_K$ and $x,y\in K$, see~\cite[Section~18.1]{LastPenrose2017}. We
abbreviate $D_xH=D_xH(\eta)$ and $D^2_{x,y}H=D^2_{x,y}H(\eta)$.

Finally, for a random
variable $Y$ and $p\ge1$, we write $\norm{Y}_p=(\EE\abs{Y}^p)^{1/p}$.

\subsection{The affine-invariant measure}\label{subsec:affine-measure}

At unit intensity, the probability that a cap of area one
contains no point of $\eta$ is $e^{-1}$, independently of
the shape of $K$. Caps of area one thus provide a natural
scale for studying the boundary of the random polygon.
For $\theta\in S^1$, let $\ell(\theta)$ be the length of
the chord cutting off $C(1,\theta)$, see the left panel of Figure \ref{fig:caps}.
Following~\cite{Pardon2011}, we define a measure $\mu_K$
on $S^1$ by
\begin{equation}\label{eq:affine-measure}
	\mu_K(\dd\theta)=\ell(\theta)^2\,\dd\theta,
	\qquad L=\mu_K(S^1).
\end{equation}
If $T$ is an area-preserving affine transformation
and $\varphi_T:S^1\to S^1$ is the induced map on the
outer normal directions, then
$\mu_{TK}(\varphi_T(I))=\mu_K(I)$ for every Borel set
$I\subseteq S^1$, see~\cite[Proposition~4.1]{Pardon2011}
for orientation-preserving transformations.
For reflections, this follows directly from~\eqref{eq:affine-measure}.
In particular, the total mass $L$ is invariant under all
area-preserving affine transformations in the plane.

The uniformity of the geometric estimates below rests on compactness of cap
configurations modulo area-preserving affine transformations. To explain
this, consider a cap of area one together with its cutting chord. There exists an area-preserving affine transformation
which maps the cutting chord onto $[0,1]\times\{0\}$
and places the cap in the upper half-plane with a highest
point vertically above the midpoint of the chord. Convexity and the assumption $V\ge2$ ensure that every
horizontal section of the normalised cap has length
at most two, see~\cite[Lemma~3.7]{Pardon2011}. The height of the normalised cap is at
most two, since it contains the triangle spanned by the cutting chord and a
highest point. All such normalised caps therefore lie in a fixed bounded
rectangle and form a relatively compact family in the Hausdorff metric by
Blaschke's selection theorem. The compactness of the space of cap
configurations modulo area-preserving affine transformations is proved
in~\cite[Lemma~5.2]{Pardon2011}. An analogous result for pairs of caps with
prescribed areas and a prescribed positive intersection area strictly smaller
than either cap area is proved in~\cite[Lemma~5.4]{Pardon2011}.

We use pairs of caps of unit area with intersection area $1/2$. The following
lemma bounds the $\mu_K$-measure of the interval between their directions and
compares the cap areas at a common point of $K$, see the right panel of Figure \ref{fig:caps}.

\begin{lemma}\label{lem:adjacent-caps}
	There are absolute constants $c_0,C_0,H_0\in(0,\infty)$ with the following
	property. If $\alpha<\beta<\alpha+\pi$ and
	\begin{equation}\label{eq:half-overlap}
		\abs{C(1,\alpha)\cap C(1,\beta)}=\frac12,
	\end{equation}
	then $c_0\le\mu_K([\alpha,\beta])\le C_0$. Moreover, for every $x\in K$,
	\begin{equation}\label{eq:depth-comparison}
		a_\beta(x)\le H_0(1+a_\alpha(x)),
		\qquad a_\alpha(x)\le H_0(1+a_\beta(x)).
	\end{equation}
	For each $\alpha$, there is a $\beta\in(\alpha,\alpha+\pi)$ satisfying~\eqref{eq:half-overlap}.
\end{lemma}

\begin{proof}
	The existence of $\beta$ follows from continuity of the intersection area,
	which equals one at $\beta=\alpha$ and zero at $\beta=\alpha+\pi$ since
	$V\ge2$. The bounds on $\mu_K([\alpha,\beta])$ are given
	in~\cite[Equation~(5.2)]{Pardon2011}.
	
	To prove~\eqref{eq:depth-comparison}, we apply an
	area-preserving affine transformation such that the
	cutting chords of the two caps of unit area are perpendicular
	and have equal length, as in the proof
	of~\cite[Proposition~6.1 and Figure~8]{Pardon2011}.
	We retain the notation $\alpha,\beta,x$ for the
	transformed directions and point.
	Let $w_\alpha(x)$ be the length of the chord of the
	normalised body through $x$ perpendicular to $u_\alpha$.
	By~\cite[Equation~(6.7)]{Pardon2011},
	\[
	\abs{C(x,\beta)\setminus C(x,\alpha)}
	\le C(1+w_\alpha(x)^2).
	\]
	In this normalisation, the length $\ell(\alpha)$ of
	the chord cutting off the cap of unit area is bounded
	by an absolute constant, say $R$.
	By~\cite[Lemma~3.6]{Pardon2011}, we have
	$w_\alpha(x)\le R\sqrt{a_\alpha(x)}$ if $a_\alpha(x)\ge1$,
	while~\cite[Lemma~3.7]{Pardon2011} gives
	$w_\alpha(x)\le2R$ if $a_\alpha(x)\le1$.
	Consequently,
	\[
	a_\beta(x)
	\le a_\alpha(x)+C(1+w_\alpha(x)^2)
	\le C(1+a_\alpha(x)).
	\]
	Interchanging the two caps and reflecting the body
	gives the reverse inequality.
	Since the affine transformation preserves areas,
	both estimates hold in the original configuration as well.
\end{proof}

The next estimate concerns two arbitrary directions. For $\alpha,\beta\in
S^1$, let $J(\alpha,\beta)$ denote the shorter circular arc joining them,
where either semicircle may be chosen if the directions are antipodal. We set
$J(\alpha,\alpha)=\{\alpha\}$.

\begin{lemma}\label{lem:overlap}
	For every $\varepsilon\in(0,1]$, there are constants
	$c_\varepsilon,C_\varepsilon\in(0,\infty)$ such that
	\begin{equation}\label{eq:overlap}
		\int_K e^{-\varepsilon a_\alpha(x)-\varepsilon a_\beta(x)}\,\dd x
		\le C_\varepsilon e^{-c_\varepsilon\mu_K(J(\alpha,\beta))}.
	\end{equation}
	The constants are independent of $K$, $\alpha$ and $\beta$.
\end{lemma}

\begin{proof}
	For $\varepsilon=1$, this is~\cite[Lemma~7.4]{Pardon2011}. To treat $\varepsilon<1$, put $S(x)=a_\alpha(x)+a_\beta(x)$ and
	$t=\varepsilon/(2-\varepsilon)$. For $0<\varepsilon<1$, H\"older's inequality
	gives
	\[
	\int_K e^{-\varepsilon S(x)}\,\dd x
	\le\left(\int_K e^{-S(x)}\,\dd x\right)^t
	\left(\int_K e^{-\varepsilon S(x)/2}\,\dd x\right)^{1-t}.
	\]
	Since $S(x)\ge a_\alpha(x)$, the second integral on the
	right-hand side is bounded by
	\[
	\int_K e^{-\varepsilon a_\alpha(x)/2}\,\dd x
	=\int_0^V e^{-\varepsilon r/2}\,\dd r
	\le\frac{2}{\varepsilon},
	\]
	where the equality follows from~\eqref{eq:cap-integration}. Applying the case $\varepsilon=1$ to the first
	integral proves the claim.
\end{proof}

The geometric ingredient behind~\eqref{eq:overlap} is that the intersection area of two caps of unit area decays exponentially in the $\mu_K$-measure of the arc joining their directions, see~\cite[Lemma~7.3]{Pardon2011}.
This estimate is obtained by considering successive
caps of unit area with pairwise consecutive intersection
area $1/2$ and using compactness of the corresponding
cap configurations.

\subsection{Expectations and variances}\label{subsec:pardon-argument}

The remaining estimates we need from~\cite{Pardon2011} concern the
expectations and variances of the two functionals. By~\cite[Theorem~1.2 and
Section~9]{Pardon2011},
\begin{equation}\label{eq:pardon-comparison}
	\EE N\asymp\EE A\asymp\Var N\asymp\Var A\asymp L.
\end{equation}
The lower variance bounds rely on the results of~\cite{BaranyReitzner2010}, as used
in~\cite[Proposition~8.1]{Pardon2011}. By~\eqref{eq:pardon-comparison}
and~\cite[Equation~(1.4)]{Pardon2011}, we also have $L\ge c\log V$. All these
estimates hold with absolute constants for sufficiently large $V$. In
particular, we may assume that $L\ge1$.

\subsection{An angular decomposition}\label{subsec:angular-decomposition}

Starting with $\alpha_1=0$, choose $\alpha_{i+1}\in(\alpha_i,\alpha_i+\pi)$
inductively so that the consecutive caps of unit area have intersection area
$1/2$. Let $m$ be the smallest index for which $\alpha_{m+1}\ge2\pi$. Such an
index exists by the positive lower bound on the $\mu_K$-measure of each
interval in Lemma~\ref{lem:adjacent-caps}. The intervals
\begin{equation}\label{eq:intervals}
	I_i=[\alpha_i,\alpha_{i+1})\quad(1\le i<m),
	\qquad I_m=[\alpha_m,2\pi)
\end{equation}
partition $S^1$. For $i\in\{1,\ldots,m\}$, we also put
$J_i=[\alpha_i,\alpha_{i+1}]$. Thus $I_i\subseteq J_i$, every $J_i$ has
angular length less than $\pi$, and the last interval $J_m$ may extend beyond
$2\pi$. Angles are understood modulo $2\pi$ when used as arguments of cap or
support functions.

By Lemma~\ref{lem:adjacent-caps}, each of the first $m-1$ intervals has
$\mu_K$-measure between $c_0$ and $C_0$, while the last interval has
$\mu_K$-measure at most $C_0$. Consequently, $c_0(m-1)\le L\le C_0m$. Since
$L\ge1$, we obtain
\begin{equation}\label{eq:m-L}
	m\asymp L.
\end{equation}

For $i,j\in\{1,\ldots,m\}$, let $\rho(i,j)=\min\{\abs{i-j},m-\abs{i-j}\}$ be
the cyclic distance between the indices. If $i\ne j$, either circular arc
between $\alpha_i$ and $\alpha_j$ consists, up to endpoints, of at least
$\rho(i,j)$ intervals of the partition. All but possibly $I_m$ have
$\mu_K$-measure at least $c_0$. Hence
\begin{equation}\label{eq:cyclic-mass}
	\mu_K(J(\alpha_i,\alpha_j))\ge c_0(\rho(i,j)-1).
\end{equation}
For $i=j$, the inequality holds trivially. Let $\varepsilon\in(0,1]$, to be fixed in the proof of Lemma~\ref{lem:differences} below, and define
\begin{equation}\label{eq:weights}
	h_i(x)=e^{-\varepsilon a_{\alpha_i}(x)},
	\qquad q(x)=\sum_{i=1}^m h_i(x),
	\qquad B(x,y)=\sum_{i=1}^m h_i(x)h_i(y).
\end{equation}
Here $h_i$ and $q$ are functions on $K$, whereas $B$ is a function on $K^2$.

\subsection{Local vertex counts and local missed areas}\label{subsec:local-functionals}

\begin{figure}[t]
	\centering
	\begin{tikzpicture}[
		>=Latex, line cap=round, line join=round,
		every node/.style={font=\small,inner sep=2pt},
		normal/.style={->,semithick},
		leader/.style={->,thin},
		bound/.style={thin,densely dashed}
		]
		\def\angA{-5}
		\def\angB{35.582285}
		\def\outline{(-1.35,-0.65)--(-0.45,-1.15)--(0.85,-0.95)--
			(1.45,-0.40)--(1.42,0.45)--(1.00,1.10)--(-0.55,1.12)--
			(-1.45,0.35)--cycle}
		
		\begin{scope}
			\draw[thick] (0,0) ellipse [x radius=2.2,y radius=1.7];
			\fill[black!7] \outline;
			\draw[semithick] \outline;
			\draw[very thick] (1.45,-0.40)--(1.42,0.45)--(1.00,1.10);
			\foreach \p in {(-1.35,-0.65),(-0.45,-1.15),(0.85,-0.95),
				(1.45,-0.40),(1.42,0.45),(1.00,1.10),(-0.55,1.12),(-1.45,0.35)}
			\fill \p circle (1.15pt);
			\draw[normal] (1.45,-0.40)--++(\angA:1.04)
			node[right] {$u_{\alpha_i}$};
			\draw[normal] (1.00,1.10)--++(\angB:1.05)
			node[above right] {$u_{\alpha_{i+1}}$};
			\draw[normal] (1.435,0.025)--++(2.021365:0.47);
			\draw[normal] (1.21,0.775)--++(32.875:0.47);
			\node at (-1.81,-0.32) {$K$};
			\node at (-0.20,-0.10) {$Q$};
			\node (count) at (0.25,2.13) {$N_i(Q)=2$};
		\end{scope}
		
		\begin{scope}[xshift=6.9cm]
			\coordinate (pa) at (1.45,-0.40);
			\coordinate (pb) at (1.00,1.10);
			\coordinate (z) at (1.34,0.99);
			\coordinate (ea) at (1.58793408,1.17659377);
			\coordinate (eb) at (0.62002558,1.63108950);
			\fill[black!23] (pa)--(ea)
			arc[start angle=43.79768285,end angle=73.63055611,
			x radius=2.2,y radius=1.7]
			--(pb)--(1.42,0.45)--cycle;
			\draw[thick] (0,0) ellipse [x radius=2.2,y radius=1.7];
			\fill[black!7] \outline;
			\draw[semithick] \outline;
			\draw[bound] (pa)--(ea);
			\draw[bound] (pb)--(eb);
			\draw[thin] (1.42,0.45)--(z)--++(98.426969:0.23);
			\draw[thin] (pb)--(z)--++(-17.927920:0.30);
			\draw[normal] (z)--++(8.426969:1.12);
			\draw[normal] (z)--++(72.072080:1.12);
			\draw[semithick,->] ($(z)+(8.426969:0.70)$)
			arc[start angle=8.426969,end angle=72.072080,radius=0.70];
			\fill (z) circle (1.5pt);
			\node (zlabel) at (2.62,0.30) {$z$};
			\draw[leader] (zlabel.west)--($(z)!0.06!(zlabel.west)$);
			\node[anchor=west] at ($(z)+(8.426969:1.13)$) {$\vartheta_Q(z)$};
			\node[anchor=west] at ($(z)+(52:1.13)$) {$\mathcal V_Q(z)$};
			\node (area) at (-0.45,2.18) {$A_i(Q)$};
			\draw[leader] (area.south east)--(1.08,1.36);
			\node at (-1.81,-0.32) {$K$};
			\node at (-0.20,-0.10) {$Q$};
		\end{scope}
	\end{tikzpicture}
	\caption{The angular decomposition for a polygon $Q\subset K$.
		Left: The two sides of $Q$ whose outer normal directions belong to $I_i$.
		Right: The darker shaded region consists of the points contributing to $A_i(Q)$.
		For the marked point $z\in K\setminus Q$, the two supporting lines through
		$z$ determine the arc $\mathcal V_Q(z)$ and its initial direction
		$\vartheta_Q(z)$.}
	\label{fig:local-functionals}
\end{figure}
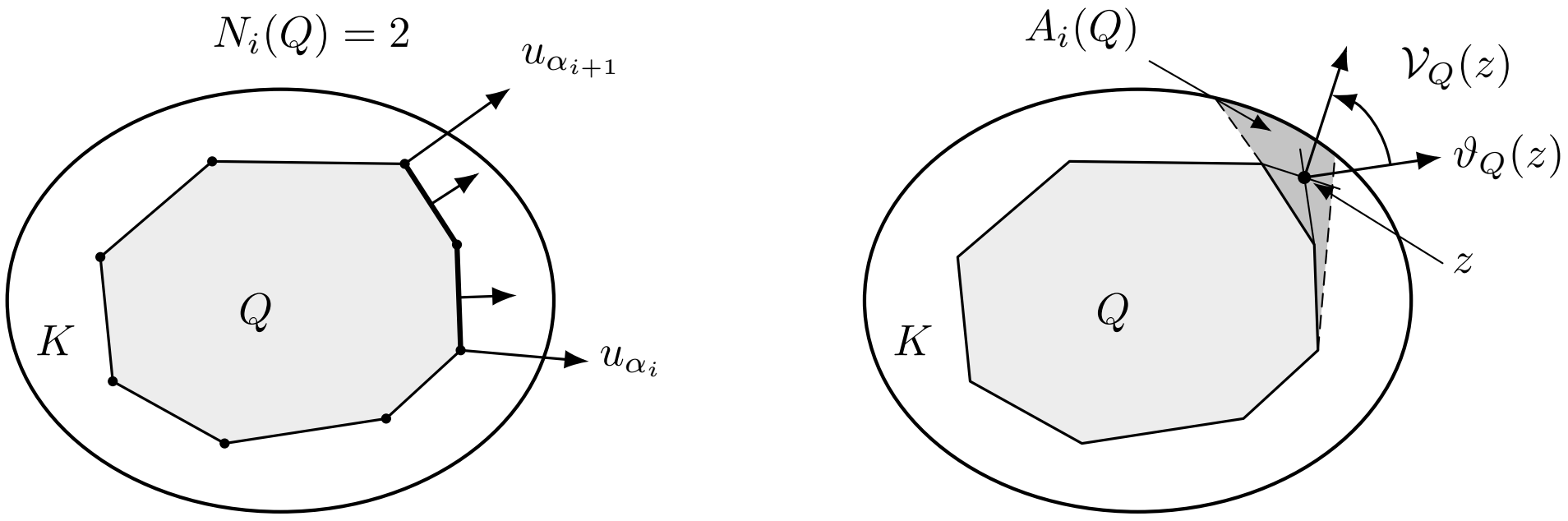

Let $I_1,\ldots,I_m$ be the intervals defined
in~\eqref{eq:intervals} and let $Q\subset K$ be a polygon
with nonempty interior. For $i\in\{1,\ldots,m\}$,
let $N_i(Q)$ denote the number of sides of $Q$ whose
outer unit normal has direction in $I_i$.
Since a polygon has as many sides as vertices and the
intervals partition $S^1$, we have
$N(Q)=\sum_{i=1}^m N_i(Q)$, see the left panel of Figure \ref{fig:local-functionals}.

For the missed area, we give a precise formulation of the angular
decomposition illustrated in~\cite[Figure~1]{Pardon2011}. For $z\in K\setminus
Q$, consider the set of directions in which $z$ lies strictly beyond a
supporting line of $Q$,
\[
\mathcal V_Q(z)=\{\theta\in S^1:\langle z,u_\theta\rangle>h_Q(\theta)\},
\]
see the right panel of Figure \ref{fig:local-functionals}.
It consists of the directions of unit vectors having positive scalar product
with every vector in $z-Q$. Since it suffices to check this condition at the
vertices of $Q$, the set is a finite intersection of open semicircles. Strict
separation ensures that it is nonempty, and the nonempty interior of $Q$
implies that it is an open circular arc of length strictly less than $\pi$.
Denote its initial endpoint in the positive angular orientation by
$\vartheta_Q(z)$. For $i\in\{1,\ldots,m\}$, define
\begin{equation}\label{eq:local-area}
	A_i(Q)=\abs{\{z\in K\setminus Q:\vartheta_Q(z)\in I_i\}},
\end{equation}
see again the right panel of Figure \ref{fig:local-functionals}.
The map $z\mapsto\vartheta_Q(z)$ is continuous on $K\setminus Q$ as a map into
$S^1$. Indeed, the function $\theta\mapsto\langle
z,u_\theta\rangle-h_Q(\theta)$ is strictly negative just before the initial
endpoint and strictly positive just after it. These signs persist under
sufficiently small perturbations of $z$, confining the initial endpoint to an
arbitrarily small arc. The same argument applies when $Q$ varies in the
Hausdorff metric, by uniform convergence of the support functions. In
particular, the sets in~\eqref{eq:local-area} form a measurable partition of
$K\setminus Q$, so that $A(Q)=\sum_{i=1}^m A_i(Q)$, and the local areas \eqref{eq:local-area} are
measurable functions of $Q$.

We will use two properties of this decomposition. First, if $Q$ and $Q'$ are
polygons with nonempty interior and $h_Q=h_{Q'}$ on $J_i$, then
$A_i(Q)=A_i(Q')$. Moreover, $N_i(Q)=N_i(Q')$ provided neither endpoint of
$I_i$ is a side normal of either polygon. Indeed, for each $z\in K$, the sign
of $\langle z,u_\theta\rangle-h_Q(\theta)$ on $J_i$ determines whether
$z\notin Q$ and $\vartheta_Q(z)$ lies in the interior of $I_i$. Points whose
initial direction coincides with an endpoint of $I_i$ lie on a supporting line
of $Q$ and form a set of area zero. The assertion for $N_i$ follows because
the side normals of a polygon are precisely the directions at which its
support function is not differentiable.

Second, for almost every point $z$ contributing to $A_i(Q)$, there is a
direction $\theta\in J_i$ such that $\langle z,u_\theta\rangle>h_Q(\theta)$.
Similarly, each side counted by $N_i(Q)$ can be assigned a distinct vertex of
$Q$ that is a supporting point for some direction in $J_i$. To do so, we
choose the endpoint of the side that becomes the supporting point as the
direction rotates positively past the side normal.

If $Q$ has empty interior, including the case $Q=\varnothing$,
we put $N_i(Q)=N(Q)/m$ and $A_i(Q)=A(Q)/m$.
We abbreviate $N_i=N_i(P)$ and $A_i=A_i(P)$.
For a finite point configuration $\zeta\in\mathcal N_K$,
we let $F_i(\zeta)=N_i(\conv\zeta)$ or
$F_i(\zeta)=A_i(\conv\zeta)$, according to whether
$F=N$ or $F=A$.
Writing $F_i=F_i(\eta)$, we have
$F=\sum_{i=1}^m F_i$ with these conventions.

\section{Proof of Theorem~\ref{thm:main}}\label{sec:proof}

\subsection{Bounds for the local differences}\label{subsec:differences}

Recall the angular decomposition of $F=N$ or $F=A$
into local contributions $F_i$, $i\in\{1,\ldots,m\}$,
associated with the intervals $I_1,\ldots,I_m$ introduced
in Section~\ref{subsec:angular-decomposition}.
We study the effect of inserting one or two points of $K$
on these contributions.
The following lemma shows that the fourth moments of
the differences can be controlled by the
functions $h_i$ defined in~\eqref{eq:weights}, which
decay exponentially in the cap areas of the inserted points.

\begin{lemma}\label{lem:differences}
	There exist absolute constants $\varepsilon\in(0,1)$ and $C\in(0,\infty)$
	such that, for either choice $F=N$ or $F=A$ and every $i\in\{1,\ldots,m\}$,
	\begin{equation}\label{eq:strategy-differences}
		\norm{D_xF_i}_4\le Ch_i(x),
		\qquad \norm{D^2_{x,y}F_i}_4\le Ch_i(x)h_i(y),
	\end{equation}
	where the functions $h_i$ are defined in~\eqref{eq:weights}.
	The first inequality holds for Lebesgue-almost every $x\in K$ and the
	second for Lebesgue-almost every $(x,y)\in K^2$.
\end{lemma}

\begin{proof}
	Fix $i\in\{1,\ldots,m\}$ and let $R_i=\min_{p\in\eta}a_{\alpha_i}(p)$,
	with the convention that $R_i=V$ if $\eta=\varnothing$. Recall that the
	image of $\eta$ under the map $p\mapsto a_{\alpha_i}(p)$ is a Poisson
	 process of unit intensity on $[0,V]$. Thus $R_i\stackrel{d}=E\wedge V$,
	where $E$ is an exponential random variable with mean one.
	
	For the following geometric argument we work on the event
	$\mathcal E=\{\#\eta\ge3\}$, on which the random polygon $P$
	has nonempty interior almost surely.
	Moreover, for Lebesgue-almost every $(x,y)\in K^2$,
	almost surely no two points of $\eta\cup\{x,y\}$ have
	the same projection onto any of the finitely many
	interval end directions.
	Hence neither $P$ nor any of the random polygons obtained
	by inserting $x$, $y$ or both has a side normal at
	an interval endpoint.
	Let $p_i$ be the unique supporting point of $P$
	in direction $\alpha_i$, so that $a_{\alpha_i}(p_i)=R_i$.
	
	Suppose that $z\in K$ satisfies $\langle z-p_i,u_\theta\rangle\ge0$ for
	some $\theta\in J_i$. Since $J_i$ has angular length less than $\pi$,
	$u_\theta$ is a nonnegative linear combination of the two end normals.
	At least one of $\langle z-p_i,u_{\alpha_i}\rangle$ and
	$\langle z-p_i,u_{\alpha_{i+1}}\rangle$ must therefore be nonnegative.
	In the first case, $a_{\alpha_i}(z)\le R_i$. In the second case,
	two applications of~\eqref{eq:depth-comparison} yield
	\[
	a_{\alpha_i}(z)\le H_0(1+a_{\alpha_{i+1}}(z))
	\le H_0(1+a_{\alpha_{i+1}}(p_i))\le H_1(1+R_i),
	\]
	where $H_1=\max\{1,H_0(1+H_0)\}$. Both cases are thus covered by the bound
	$a_{\alpha_i}(z)\le H_1(1+R_i)$.
	
	For $r\in[0,V]$, put $C_i(r)=C(\min\{V,H_1(1+r)\},\alpha_i)$ and define
	$M_i=\#(\eta\cap C_i(R_i))$. If $Q$ is a polygon with $P\subseteq Q\subseteq K$,
	then every supporting point $z$ of $Q$ in a direction $\theta\in J_i$
	satisfies $\langle z,u_\theta\rangle=h_Q(\theta)\ge
	\langle p_i,u_\theta\rangle$ and consequently lies in $C_i(R_i)$.
	The same is true of any point $z\in K$ for which
	$\langle z,u_\theta\rangle>h_Q(\theta)$ for some $\theta\in J_i$.
	By the properties of the decomposition in
	Section~\ref{subsec:local-functionals}, we conclude that, for every hull
	$Q$ obtained by inserting at most two points into the original configuration,
	\begin{equation}\label{eq:local-envelope}
		N_i(Q)\le M_i+2,
		\qquad A_i(Q)\le H_1(1+R_i).
	\end{equation}
	Indeed, each side counted by $N_i(Q)$ is assigned a distinct vertex in the
	cap, which contains at most $M_i$ original points and two additional ones.
	The set contributing to $A_i(Q)$ is contained in the same cap. In both bounds, the cap depends only on the original configuration.
	
	Let $x,y\in K$ and suppose that $x\notin C_i(R_i)$. Then $\langle x,u_\theta\rangle<h_P(\theta)$ for every
	$\theta\in J_i$. Since
	$h_{\conv(P\cup\{y\})}(\theta)\ge h_P(\theta)$,
	inserting $x$ leaves the support function on $J_i$
	unchanged both for $P$ and for $\conv(P\cup\{y\})$. By the locality of the contributions
	$F_i$, this implies that both $D_xF_i$ and $D^2_{x,y}F_i$ vanish on the event 
	$\mathcal E$, see Figure \ref{fig:localisation}. By symmetry, the same holds if $y\notin C_i(R_i)$. With $U_i=1+R_i+M_i$, it follows
	from~\eqref{eq:local-envelope} that
	\begin{align}\label{eq:pointwise-differences}
		|D_xF_i|\ind_{\mathcal E}
		&\le CU_i\ind\{x\in C_i(R_i)\},\notag\\
		|D^2_{x,y}F_i|\ind_{\mathcal E}
		&\le CU_i\ind\{x,y\in C_i(R_i)\}.
	\end{align}

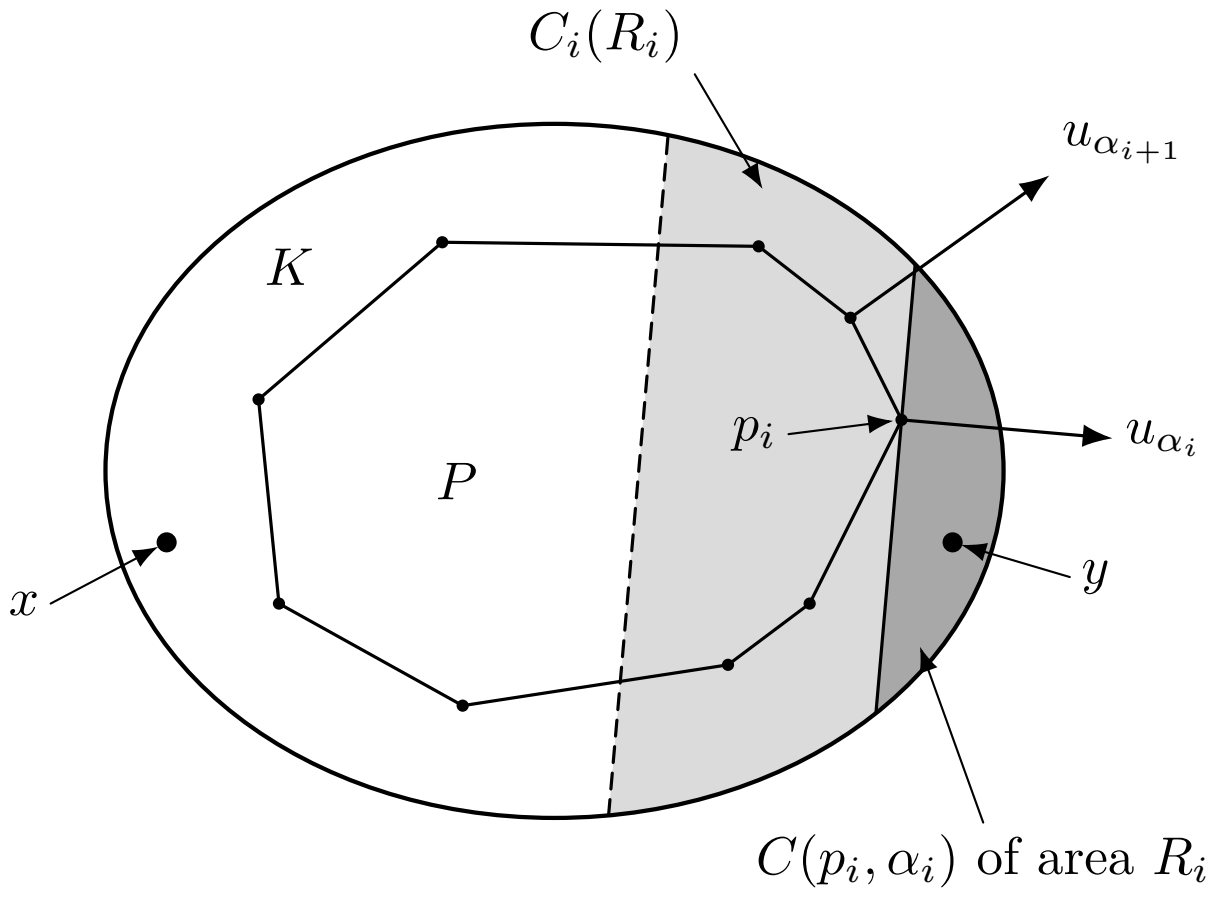
\begin{figure}[t]
	\centering
	\begin{tikzpicture}[
		scale=1.35, >=Latex, line cap=round, line join=round,
		every node/.style={font=\small,inner sep=2pt},
		normal/.style={->,semithick},
		leader/.style={->,thin}
		]
		\coordinate (p) at (1.7,0.25);
		\coordinate (q) at (1.45,0.75);
		\coordinate (x) at (-1.90,-0.35);
		\coordinate (y) at (1.95,-0.35);
		\coordinate (a) at (1.57423178,-1.18753735);
		\coordinate (b) at (1.76675418,1.01300380);
		\coordinate (c) at (0.26478751,-1.68764195);
		\coordinate (d) at (0.55633372,1.64474647);
		\begin{scope}
			\clip (0,0) ellipse [x radius=2.2,y radius=1.7];
			\fill[black!14]
			($(c)!-2!(d)$)--($(c)!3!(d)$)--
			($(c)!3!(d)+(6,0)$)--($(c)!-2!(d)+(6,0)$)--cycle;
			\fill[black!34]
			($(a)!-2!(b)$)--($(a)!3!(b)$)--
			($(a)!3!(b)+(6,0)$)--($(a)!-2!(b)+(6,0)$)--cycle;
		\end{scope}
		\draw[thick] (0,0) ellipse [x radius=2.2,y radius=1.7];
		\draw[semithick,densely dashed] (c)--(d);
		\draw[semithick] (a)--(b);
		\draw[semithick]
		(-1.35,-0.65)--(-0.45,-1.15)--(0.85,-0.95)--
		(1.25,-0.65)--(p)--(q)--(1.00,1.10)--
		(-0.55,1.12)--(-1.45,0.35)--cycle;
		\foreach \pt in {(-1.35,-0.65),(-0.45,-1.15),(0.85,-0.95),
			(1.25,-0.65),(1.7,0.25),(1.45,0.75),(1.00,1.10),
			(-0.55,1.12),(-1.45,0.35)}
		\fill \pt circle (0.85pt);
		\draw[normal] (p)--++(-5:1.04) node[right] {$u_{\alpha_i}$};
		\draw[normal] (q)--++(35.582285:1.20)
		node[above right] {$u_{\alpha_{i+1}}$};
		\fill (x) circle (1.4pt);
		\fill (y) circle (1.4pt);
		\node (xl) at (-2.60,-0.65) {$x$};
		\draw[leader] (xl.east)--($(x)!0.07!(xl.east)$);
		\node (yl) at (2.65,-0.52) {$y$};
		\draw[leader] (yl.west)--($(y)!0.07!(yl.west)$);
		\node at (-1.30,1.0) {$K$};
		\node at (-0.48,-0.05) {$P$};
		\node (pl) at (0.98,0.18) {$p_i$};
		\draw[leader] (pl.east)--($(p)!0.07!(pl.east)$);
		\node (bigcap) at (0.25,2.13) {$C_i(R_i)$};
		\draw[leader] (bigcap.south east)--(1.02,1.38);
		\node[align=center] (smallcap) at (2.10,-1.91)
		{$C(p_i,\alpha_i)$ of area $R_i$};
		\draw[leader] (smallcap.north)--(1.79,-0.86);
	\end{tikzpicture}
	\caption{Localisation of the difference operators. The dark cap
		$C(p_i,\alpha_i)$ has area $R_i$ and contains no point of the original
		configuration in its interior. The enlarged cap $C_i(R_i)$ is determined by
		the original configuration, with its size chosen schematically in this figure. Both $x$
		and $y$ belong to $K\setminus P$, but $x\notin C_i(R_i)$ and
		$y\in C_i(R_i)$. Inserting $x$ leaves the local contribution $F_i$
		unchanged, even after the insertion of $y$.}
	\label{fig:localisation}
\end{figure}

	The random variables $M_i$ and $U_i$ are defined on the entire probability
	space, including $\mathcal E^c$. To estimate their unconditional moments,
	we return to the image process on $[0,V]$.
	Conditional on $R_i=r<V$, the points of this process after its first point
	at $r$ form a Poisson process of unit intensity on $(r,V]$. Thus the
	conditional distribution of $M_i$ is that of
	\[
	1+\operatorname{Poisson}(\min\{V,H_1(1+r)\}-r),
	\]
	where $\operatorname{Poisson}(s)$ denotes a Poisson random variable with
	mean $s\in(0,\infty)$. If $R_i=V$, then $M_i=0$ almost surely. Since the fourth moment of
	a Poisson random variable of mean $s$ is bounded by $C(1+s)^4$, we obtain
	$\EE[U_i^4\mid R_i]\le C(1+R_i)^4$. In particular, for $t\ge0$,
	\begin{equation}\label{eq:truncated-tail}
		\EE[U_i^4\ind\{R_i\ge t\}]
		\le C\int_t^\infty(1+r)^4e^{-r}\,\dd r\le Ce^{-t/2},
	\end{equation}
	where the first inequality follows from
	$R_i\stackrel{d}=E\wedge V$ and the estimate
	\[
	\EE[(1+(E\wedge V))^4\ind\{E\wedge V\ge t\}]
	\le \EE[(1+E)^4\ind\{E\ge t\}].
	\]
	
	The inclusion $x\in C_i(R_i)$ implies $a_{\alpha_i}(x)\le H_1(1+R_i)$.
	Using this implication in~\eqref{eq:pointwise-differences} and
	applying~\eqref{eq:truncated-tail} with
	$t=\max\{0,a_{\alpha_i}(x)/H_1-1\}$ for the first difference and
	$t=\max\{0,\max\{a_{\alpha_i}(x),a_{\alpha_i}(y)\}/H_1-1\}$ for the
	second, we obtain
	\begin{align*}
		\EE[|D_xF_i|^4\ind_{\mathcal E}]
		&\le Ce^{-a_{\alpha_i}(x)/(2H_1)},\\
		\EE[|D^2_{x,y}F_i|^4\ind_{\mathcal E}]
		&\le Ce^{-\max\{a_{\alpha_i}(x),a_{\alpha_i}(y)\}/(2H_1)}.
	\end{align*}
	
	On the complementary event $\mathcal E^c$, every hull
	obtained by inserting at most two points has at most
	four vertices and its missed area is at most $V$.
	Both absolute differences are thus bounded by $C(1+V)$.
	Since $\PP(\mathcal{E}^c)=e^{-V}(1+V+V^2/2)$,
	the contribution of this event to either fourth
	moment is at most
	\[
	C(1+V)^4(1+V+V^2/2)e^{-V}
	\le C(1+V)^6e^{-V}\le Ce^{-V/2}.
	\]
	As $a_\theta(z)\le V$ for every $z\in K$ and $H_1\ge1$, this contribution
	is bounded by the right-hand side of either of the preceding inequalities,
	up to an absolute constant. Using $\max\{a,b\}\ge(a+b)/2$ for $a,b\ge0$
	and taking fourth roots, we obtain~\eqref{eq:strategy-differences} with
	$\varepsilon=1/(16H_1)$.
\end{proof}

\subsection{Integrals of the cap functions}\label{subsec:integrating}

We fix the value of $\varepsilon$ from Lemma~\ref{lem:differences} and put
$G_{ij}=\int_K h_i(x)h_j(x)\,\dd x$ for $i,j\in\{1,\ldots,m\}$.
The following estimates will be used in Section \ref{subsec:normal-approximation}.

\begin{lemma}\label{lem:weight-integrals}
	For the functions defined in~\eqref{eq:weights}, we have
	\begin{equation}\label{eq:q-integrals}
		\max_{1\le i\le m}\int_K h_i(x)\,\dd x\le\varepsilon^{-1},
		\qquad \int_K q(x)^4\,\dd x\le Cm.
	\end{equation}
	Moreover,
	\begin{equation}\label{eq:G-row}
		\max_{1\le i\le m}\sum_{j=1}^m G_{ij}\le C.
	\end{equation}
\end{lemma}

\begin{proof}
	By~\eqref{eq:cap-integration}, for every $i\in\{1,\ldots,m\}$,
	\[
	\int_K h_i(x)\,\dd x
	=\int_0^V e^{-\varepsilon r}\,\dd r
	\le\varepsilon^{-1},
	\]
	which proves the first bound in~\eqref{eq:q-integrals}. By Lemma~\ref{lem:overlap}
	and~\eqref{eq:cyclic-mass}, we have $G_{ij}\le Ce^{-c\rho(i,j)}$.
	In particular,~\eqref{eq:G-row} follows from the estimate
	\[
	\max_{1\le i\le m}\sum_{j=1}^m e^{-c\rho(i,j)/3}
	\le 1+2\sum_{r=1}^\infty e^{-cr/3}=C<\infty.
	\]
	To prove the second bound in~\eqref{eq:q-integrals}, use $0\le h_i\le1$
	for every $i\in\{1,\ldots,m\}$ to obtain
	\[
	\int_K h_i(x)h_j(x)h_k(x)h_l(x)\,\dd x
	\le (G_{ij}G_{ik}G_{il})^{1/3}
	\le Ce^{-c(\rho(i,j)+\rho(i,k)+\rho(i,l))/3}
	\]
	for all $i,j,k,l\in\{1,\ldots,m\}$. Consequently,
	\begin{align*}
		\int_K q(x)^4\,\dd x
		&=\sum_{i,j,k,l=1}^m\int_K h_i(x)h_j(x)h_k(x)h_l(x)\,\dd x
		\le C\sum_{i=1}^m\left(\sum_{j=1}^m e^{-c\rho(i,j)/3}\right)^3
		\le Cm,
	\end{align*}
	where the last inequality follows from the preceding bound on the
	geometric series.
\end{proof}

\subsection{Normal approximation}\label{subsec:normal-approximation}

We now use the integral estimates from the previous subsection in the second-order
Poincar\'e inequality in the form given in~\cite[Theorem~2.1]{TrauthweinYukich2026}.

\begin{proposition}\label{prop:normal-approximation}
	Let $H_i$, $i\in\{1,\ldots,m\}$, be square-integrable functionals of $\eta$
	and put $H=\sum_{i=1}^m H_i$. Suppose that $\Var H>0$ and that there exists
	a constant $M\in(0,\infty)$ such that, for every $i\in\{1,\ldots,m\}$,
	\[
	\norm{D_xH_i}_4\le Mh_i(x),
	\qquad \norm{D^2_{x,y}H_i}_4\le Mh_i(x)h_i(y)
	\]
	for Lebesgue-almost every $x\in K$ and $(x,y)\in K^2$, respectively.
	Then
	\begin{equation}\label{eq:specialized-normal}
		\dK\left(\frac{H-\EE H}{\sqrt{\Var H}},Z\right)
		\le\frac{C_M\sqrt m}{\Var H},
	\end{equation}
	where $C_M\in(0,\infty)$ depends only on $M$.
\end{proposition}

\begin{proof}
	By Minkowski's inequality, $a(x):=\norm{D_xH}_4\le Mq(x)$ and
	$b(x,y):=\norm{D^2_{x,y}H}_4\le MB(x,y)$. In particular,
	$\int_K\EE[(D_xH)^2]\,\dd x\le M^2m^2V<\infty$.
	Since the intensity measure is diffuse, our difference operators agree
	almost everywhere with those on the space of counting measures (identifying
	finite point configurations with their counting measures).
	We can therefore apply~\cite[Theorem~2.1 and Remark~2.2]{TrauthweinYukich2026}
	to the centred functional $H-\EE H$. The resulting bound on the Kolmogorov distance is a linear combination of the square roots of the five integrals
	\begin{align}\label{eq:five-integrals}
		&\int_K\left(\int_K a(y)b(x,y)\,\dd y\right)^2\,\dd x,
		\qquad \int_K\left(\int_K b(x,y)^2\,\dd y\right)^2\,\dd x,\notag\\
		&\int_K a(x)^4\,\dd x,\qquad \int_{K^2}b(x,y)^4\,\dd x\,\dd y,
		\qquad \int_{K^2}a(x)^2b(x,y)^2\,\dd x\,\dd y,
	\end{align}
	divided by $\Var H$. It thus suffices to bound each of these integrals
	by $C_M m$.
	
	The function $B$ is symmetric and satisfies $B(x,y)\le\min\{q(x),q(y)\}$,
	since $0\le h_i\le1$ for every $i\in\{1,\ldots,m\}$. Moreover, by the first
	bound in~\eqref{eq:q-integrals},
	\begin{equation}\label{eq:B-row}
		\int_K B(x,y)\,\dd y
		=\sum_{i=1}^m h_i(x)\int_K h_i(y)\,\dd y
		\le\varepsilon^{-1}q(x).
	\end{equation}
	To bound the first two integrals in~\eqref{eq:five-integrals},
	we use~\eqref{eq:G-row} to obtain
	\[
	\int_K q(y)B(x,y)\,\dd y
	=\sum_{i=1}^m h_i(x)\sum_{j=1}^m G_{ij}\le Cq(x).
	\]
	Since $a(y)b(x,y)\le M^2q(y)B(x,y)$ and
	$b(x,y)^2\le M^2q(y)B(x,y)$, each of these integrals is bounded by
	\[
	C_M\int_K q(x)^2\,\dd x
	=C_M\sum_{i,j=1}^m G_{ij}\le C_Mm,
	\]
	where we used~\eqref{eq:G-row} again.

	The third integral in~\eqref{eq:five-integrals} is bounded directly by
	$M^4\int_K q(x)^4\,\dd x$. To estimate the remaining two, note that
	$B(x,y)^4\le q(x)^3B(x,y)$ and $q(x)^2B(x,y)^2\le q(x)^3B(x,y)$.
	Thus, by~\eqref{eq:B-row},
	\begin{align*}
		&\max\left\{\int_{K^2} b(x,y)^4\,\dd x\,\dd y,
		\int_{K^2}a(x)^2b(x,y)^2\,\dd x\,\dd y\right\}\\
		&\qquad\le M^4\int_K q(x)^3\left(\int_K B(x,y)\,\dd y\right)\,\dd x\\
		&\qquad\le M^4\varepsilon^{-1}\int_K q(x)^4\,\dd x.
	\end{align*}
	By Lemma~\ref{lem:weight-integrals}, the last three integrals are
	also bounded by $C_M m$. Hence all five integrals
	in~\eqref{eq:five-integrals} satisfy the required bound,
	which proves the proposition.
\end{proof}

\begin{proof}[Proof of Theorem~\ref{thm:main}]
	We apply Proposition~\ref{prop:normal-approximation} with $H_i=F_i$ for
	$i\in\{1,\ldots,m\}$, so that $H=F=\sum_{i=1}^m F_i$.
	The local contributions are square-integrable since
	$0\le N_i\le N\le\#\eta$, $0\le A_i\le A\le V$ and $\#\eta$ is a Poisson
	random variable with mean $V$. For sufficiently large $V$,
	$\Var F>0$ by~\eqref{eq:pardon-comparison}. The required difference bounds
	are provided by Lemma~\ref{lem:differences}. It follows
	from~\eqref{eq:specialized-normal} that
	\[
	\dK\left(\frac{F-\EE F}{\sqrt{\Var F}},Z\right)
	\le\frac{C\sqrt m}{\Var F}
	\le\frac{C}{\sqrt L}\le\frac{C}{\sqrt{\EE N}},
	\]
	where the last two inequalities follow from~\eqref{eq:m-L}
	and~\eqref{eq:pardon-comparison}. Moreover, all constants are absolute.
	In view of the scaling argument at the beginning of
	Section~\ref{sec:preliminaries}, this completes the proof of
	Theorem~\ref{thm:main}.
\end{proof}

\section{Depoissonization}\label{sec:depoissonization}

We prove Corollary~\ref{cor:binomial} by making the estimates
in~\cite[Section~3]{Pardon2012} quantitative. By scaling the body and the
point configurations, we may assume that $\abs K=1$. In fact, scaling does
not change the vertex count or the standardised missed area. In this
section we write $P_n$ for the Poisson polygon at intensity $\lambda=n$
and put $\nu_n=\EE N_n$, where $N_n=N(P_n)$.
We compare the pairs of random variables
\[
 (X_n,Y_n)=(N_n^{\mathrm b},N_n)
 \qquad\text{or}\qquad
 (X_n,Y_n)=(n A_n^{\mathrm b},n A_n),
\]
where $A_n=A(P_n)$. The factor $n$ in the area functionals is convenient
because the expectation and the variance of $Y_n$ are then of the same
order for both choices. Write $\mu_X=\EE X_n$, $\mu_Y=\EE Y_n$,
$\sigma_X^2=\Var X_n$ and $\sigma_Y^2=\Var Y_n$. Using this notation, the estimates
from~\cite{Pardon2011}, recalled in the introduction, give
\begin{equation}\label{eq:depoisson-poisson-moments}
 \mu_Y\asymp\sigma_Y^2\asymp\nu_n,
 \qquad c\log n\le\nu_n\le Cn^{1/3}
\end{equation}
for sufficiently large $n$, with absolute constants.

We first compare the distributions of $P_n^{\mathrm b}$
and $P_n$. For $t\in(0,1)$, let $W_t(K)$ be the wet part
of $K$, that is, the union of its caps of area $t$.
We choose $t=c_1(\log n)/n$ with a sufficiently large
absolute constant $c_1$ and put $p=\abs{W_t(K)}$.
By~\cite[Theorem~1 and Equations~(1.4)--(1.5)]
{BaranyLarman1988}, we have $p\le Ct^{2/3}$.
Moreover, according to~\cite[Theorem~1]{BaranyDalla1997},
see also~\cite[Lemma~4.2]{Vu2005}, the set $K\setminus W_t(K)$
is contained in $P_n^{\mathrm b}$ with probability at
least $1-Cn^{-3}$, uniformly over all planar convex
bodies of area one.
For the Poisson model, condition on the number $k$ of points.
If $k\ge n/2$, the same result applies since, by choosing $c_1$
sufficiently large, $t\ge c_2(\log k)/k$, where $c_2$ is the constant
required for the binomial estimate. The event $k<n/2$ has exponentially
small probability. Thus the same bound holds for $P_n$.
The wet part is closed, by compactness of the set of cap directions and continuity of the cap areas, and it contains $\partial K$. Hence $K\setminus W_t(K)$ is open in $\R^2$. If this set is contained in a convex polygon, it lies in the interior of the polygon, so no vertex of the polygon belongs to it. Thus, in both models, all vertices lie in $W_t(K)$
with probability at least $1-Cn^{-3}$.

The counts of sample points in $W_t(K)$ have binomial distribution
with parameters $n,p$ and Poisson distribution with mean $np$,
respectively. By the total variation bound from~\cite{Vervaat1969},
as used in~\cite[Equation~(3.9)]{Pardon2012}, these counts
can be coupled to coincide with probability at least $1-p$. Conditional on equal counts,
the point configurations in the wet part may be taken to be identical,
since in each model the conditional distribution is that of independent
uniform points in $W_t(K)$. The configurations outside the wet part can
then be sampled according to their respective conditional distributions.
Whenever the restrictions coincide and both polygons have all their
vertices in the wet part, the two convex hulls coincide. Consequently,
there is a coupling of the two models such that
\begin{equation}\label{eq:depoisson-coupling}
 \PP(P_n^{\mathrm b}\ne P_n)
 \le p+Cn^{-3}\le C\left(\frac{\log n}{n}\right)^{2/3}.
\end{equation}
In particular, $\dK(X_n,Y_n)$ is bounded by the right-hand side
of~\eqref{eq:depoisson-coupling}.

We next compare the expectations and variances. For every fixed
$\delta>0$, the relative expectation estimate in the proof
of~\cite[Lemma~3.2]{Pardon2012} and the variance estimate
in~\cite[Equation~(3.31)]{Pardon2012} give
\[
 \abs{\mu_X-\mu_Y}\le C_\delta n^{-1+\delta}\mu_Y,
 \qquad
 \abs{\sigma_X^2-\sigma_Y^2}
 \le C_\delta n^{-1+\delta}\max\{\mu_Y^2,\sigma_Y^2\}.
\]
These estimates are derived for a body of area $n$ and a Poisson
process of unit intensity, which is why we scale the missed area by $n$. Different conventions for hulls generated by fewer than three
Poisson points affect the first two moments by at most an exponentially
small error and do not change these bounds. Taking $\delta=1/6$ and
using~\eqref{eq:depoisson-poisson-moments}, we obtain
\begin{equation}\label{eq:depoisson-moments}
 \abs{\mu_X-\mu_Y}\le Cn^{-5/6}\nu_n,
 \qquad
 \abs{\sigma_X^2-\sigma_Y^2}\le Cn^{-5/6}\nu_n^2.
\end{equation}
In particular, $\EE N_n^{\mathrm b}\asymp\nu_n$ and
$\sigma_X^2\asymp\sigma_Y^2\asymp\nu_n$ uniformly in $K$ for
sufficiently large $n$. Moreover,
\begin{equation}\label{eq:depoisson-relative}
 \frac{\abs{\mu_X-\mu_Y}}{\sigma_X}\le Cn^{-2/3},
 \qquad
 \frac{\abs{\sigma_X^2-\sigma_Y^2}}{\sigma_X^2}\le Cn^{-1/2}.
\end{equation}

We can now apply the transference lemma 
\cite[Lemma~3.2]{BaranyReitznerPoisson2010} with $X_n$ as the target
variable and $Y_n$ as the variable for which the normal approximation
is known. By~\eqref{eq:depoisson-coupling},
\eqref{eq:depoisson-relative} and Theorem~\ref{thm:main}, it follows that
\begin{align*}
 \dK\left(\frac{X_n-\mu_X}{\sigma_X},Z\right)
 &\le C\left(\frac{1}{\sqrt{\nu_n}}+
 \left(\frac{\log n}{n}\right)^{2/3}+n^{-1/2}+n^{-2/3}\right)
 \le\frac{C}{\sqrt{\nu_n}}
 \le\frac{C}{\sqrt{\EE N_n^{\mathrm b}}},
\end{align*}
where the second inequality uses $\nu_n\le Cn^{1/3}$.
Since multiplying the missed area by $n$ does not change its
standardised distribution, this proves Corollary~\ref{cor:binomial}.\qed

\begin{remark}\label{rem:wasserstein}
 The bounds in Theorem~\ref{thm:main} and Corollary~\ref{cor:binomial}
 also hold, with possibly different absolute constants, for the
 Wasserstein distance $d_{\mathrm W}(X,Y)=\sup_f|\EE f(X)-\EE f(Y)|$,
 where the supremum is over all real-valued $1$-Lipschitz functions.
 At unit intensity,~\cite[Theorem~2.1 and Remark~2.2]{TrauthweinYukich2026}
 gives
 \[
 d_{\mathrm W}\left(\frac{F-\EE F}{\sqrt{\Var F}},Z\right)
 \le \frac{C\sqrt m}{\Var F}
 +\frac{C}{(\Var F)^{3/2}}\int_K\EE\abs{D_xF}^3\,\dd x,
 \]
 where the first term follows from the estimates for the first two integrals
 in~\eqref{eq:five-integrals}. By Lemma~\ref{lem:differences} and Minkowski's
 inequality, $\norm{D_xF}_3\le Cq(x)$. Since $q^3\le q+q^4$ and
 $\int_K q(x)\,\dd x\le m/\varepsilon$, Lemma~\ref{lem:weight-integrals} gives
 $\int_K\EE\abs{D_xF}^3\,\dd x\le Cm$.
 As $m\asymp\Var F\asymp\EE N$, both terms have the required order.
 Scaling gives the assertion for arbitrary intensity.

 For the binomial model, we use the coupling
 in~\eqref{eq:depoisson-coupling}. By
 \eqref{eq:depoisson-poisson-moments}
 and~\eqref{eq:depoisson-moments},
 we have $\EE[(X_n-Y_n)^2]\le C\nu_n$.
 Since $X_n=Y_n$ whenever the coupled polygons coincide,
 the Cauchy--Schwarz inequality and~\eqref{eq:depoisson-relative} yield
 \begin{align*}
 	d_{\mathrm W}\left(\frac{X_n-\mu_X}{\sigma_X},
 	\frac{Y_n-\mu_Y}{\sigma_Y}\right)
 	&\le
 	\frac{\EE\abs{X_n-Y_n}+\abs{\mu_X-\mu_Y}
 		+\abs{\sigma_X-\sigma_Y}}{\sigma_Y}\\
 	&\le C\sqrt{\PP(P_n^{\mathrm b}\ne P_n)}
 	+Cn^{-1/2}
 	\le C\left(\frac{\log n}{n}\right)^{1/3}.
 \end{align*}
 Here the first inequality uses the coupling bound for the Wasserstein
 distance and $\EE|X_n-\mu_X|\le\sigma_X$.
 Together with the Wasserstein bound for the Poisson model,
 $\nu_n\le Cn^{1/3}$ and
 $\EE N_n^{\mathrm b}\asymp\nu_n$, this gives the
 desired rate by the triangle inequality.
\end{remark}

\section*{Declaration of generative AI use}
The research direction and the concrete idea and strategy developed in this paper originate from the author and extend his earlier works. ChatGPT (OpenAI) was used to understand the background and the geometric construction in \cite{Pardon2011}, to write up the proofs leading to Theorem~\ref{thm:main}, and to create the figures. ChatGPT also suggested the extension to the binomial model in Corollary~\ref{cor:binomial}. The author takes full responsibility for the mathematical results and the final content.


\begin{thebibliography}{99}
	
	\bibitem{BaranyBuchta1993}
	I.~B\'ar\'any and C.~Buchta,
	\emph{Random polytopes in a convex polytope,
		independence of shape, and concentration of vertices},
	Mathematische Annalen \textbf{297} (1993), 467--498.
	
	\bibitem{BaranyDalla1997}
	I.~B\'ar\'any and L.~Dalla,
	\emph{Few points to generate a random polytope},
	Mathematika \textbf{44} (1997), 325--331.
	
	\bibitem{BaranyLarman1988}
	I.~B\'ar\'any and D.~G.~Larman,
	\emph{Convex bodies, economic cap coverings, random polytopes},
	Mathematika \textbf{35} (1988), 274--291.
	
	\bibitem{BaranyReitzner2010}
	I.~B\'ar\'any and M.~Reitzner,
	\emph{On the variance of random polytopes},
	Advances in Mathematics \textbf{225} (2010), 1986--2001.
	
	\bibitem{BaranyReitznerPoisson2010}
	I.~B\'ar\'any and M.~Reitzner,
	\emph{Poisson polytopes},
	The Annals of Probability \textbf{38} (2010), 1507--1531.
	
	\bibitem{BaranySteiger2013}
	I.~B\'ar\'any and W.~Steiger,
	\emph{On the variance of random polygons},
	Computational Geometry \textbf{46} (2013), 173--180.
	
	\bibitem{BesauGusakovaThale2024}
	F.~Besau, A.~Gusakova and C.~Th\"ale,
	\emph{Random polytopes in convex bodies:
		Bridging the gap between extremal containers},
	preprint (2024),
	\href{https://arxiv.org/abs/2411.19163}{arXiv:2411.19163}.
	
	\bibitem{BesauRosenThale2021}
	F.~Besau, D.~Rosen and C.~Th\"ale,
	\emph{Random inscribed polytopes in projective geometries},
	Mathematische Annalen \textbf{381} (2021), 1345--1372.
	
	\bibitem{BesauThale2020}
	F.~Besau and C.~Th\"ale,
	\emph{Asymptotic normality for random polytopes
		in non-Euclidean geometries},
	Transactions of the American Mathematical Society
	\textbf{373} (2020), 8911--8941.
	
	\bibitem{Buchta2012}
	C.~Buchta,
	\emph{On the boundary structure of the convex hull of
		random points},
	Advances in Geometry \textbf{12} (2012), 179--190.

	
	\bibitem{CaboGroeneboom1994}
	A.~J.~Cabo and P.~Groeneboom,
	\emph{Limit theorems for functionals of convex hulls},
	Probability Theory and Related Fields \textbf{100}
	(1994), 31--55.
	
	\bibitem{Englund1981}
	G.~Englund,
	\emph{A remainder term estimate for the normal
		approximation in classical occupancy},
	The Annals of Probability \textbf{9} (1981), 684--692.
	
	\bibitem{FodorPapvari2026}
	F.~Fodor and D.~I.~Papv\'ari,
	\emph{A central limit theorem for random disc-polygons
		in smooth convex discs},
	Discrete \& Computational Geometry
	\textbf{75} (2026), 93--110.
	
	\bibitem{Groeneboom1988}
	P.~Groeneboom,
	\emph{Limit theorems for convex hulls},
	Probability Theory and Related Fields \textbf{79}
	(1988), 327--368.
	
	\bibitem{Groeneboom2012}
	P.~Groeneboom,
	\emph{Convex hulls of uniform samples from a convex polygon},
	Advances in Applied Probability \textbf{44} (2012), 330--342.

	\bibitem{GusakovaReitznerThale2023}
	A.~Gusakova, M.~Reitzner and C.~Th\"ale,
	\emph{Variance expansion and Berry--Esseen bound for the
		number of vertices of a random polygon in a polygon},
	Annales Henri Lebesgue \textbf{6} (2023), 875--906.
	
		\bibitem{GusakovaThale2021}
	A.~Gusakova and C.~Th\"ale,
	\emph{On random convex chains, orthogonal polynomials,
		PF sequences and probabilistic limit theorems},
	Mathematika \textbf{67} (2021), 434--446.
	
	\bibitem{Hsing1994}
	T.~Hsing,
	\emph{On the asymptotic distribution of the area outside
		a random convex hull in a disk},
	The Annals of Applied Probability \textbf{4}
	(1994), 478--493.
	
	\bibitem{LachiezeReySchulteYukich2019}
	R.~Lachi\`eze-Rey, M.~Schulte and J.~E.~Yukich,
	\emph{Normal approximation for stabilizing functionals},
	The Annals of Applied Probability \textbf{29}
	(2019), 931--993.
	
	\bibitem{LastPeccatiSchulte2016}
	G.~Last, G.~Peccati and M.~Schulte,
	\emph{Normal approximation on Poisson spaces:
		Mehler's formula, second order Poincar\'e inequalities
		and stabilization},
	Probability Theory and Related Fields \textbf{165}
	(2016), 667--723.
	
	\bibitem{LastPenrose2017}
	G.~Last and M.~Penrose,
	\emph{Lectures on the Poisson Process},
	Institute of Mathematical Statistics Textbooks, Vol.~7,
	Cambridge University Press, Cambridge, 2017.
	
	\bibitem{Pardon2011}
	J.~Pardon,
	\emph{Central limit theorems for random polygons
		in an arbitrary convex set},
	The Annals of Probability \textbf{39}
	(2011), 881--903.
	
	\bibitem{Pardon2012}
	J.~Pardon,
	\emph{Central limit theorems for uniform model random polygons},
	Journal of Theoretical Probability \textbf{25}
	(2012), 823--833.
	
	\bibitem{Reitzner2005}
	M.~Reitzner,
	\emph{Central limit theorems for random polytopes},
	Probability Theory and Related Fields \textbf{133}
	(2005), 483--507.
	
	\bibitem{RenyiSulanke1963}
	A.~R\'enyi and R.~Sulanke,
	\emph{\"Uber die konvexe H\"ulle von $n$ zuf\"allig
		gew\"ahlten Punkten},
	Zeitschrift f\"ur Wahrscheinlichkeitstheorie und
	Verwandte Gebiete \textbf{2} (1963), 75--84.
	
	\bibitem{RenyiSulanke1964}
	A.~R\'enyi and R.~Sulanke,
	\emph{\"Uber die konvexe H\"ulle von $n$ zuf\"allig
		gew\"ahlten Punkten. II},
	Zeitschrift f\"ur Wahrscheinlichkeitstheorie und
	Verwandte Gebiete \textbf{3} (1964), 138--147.
	
	\bibitem{SchuettWerner1992}
	C.~Sch\"utt and E.~Werner,
	\emph{The convex floating body of almost polygonal bodies},
	Geometriae Dedicata \textbf{44} (1992), 169--188.
	
	\bibitem{Thale2018}
	C.~Th\"ale,
	\emph{Central limit theorem for the volume of random
		polytopes with vertices on the boundary},
	Discrete \& Computational Geometry \textbf{59}
	(2018), 990--1000.
	
	\bibitem{ThaleTurchiWespi2018}
	C.~Th\"ale, N.~Turchi and F.~Wespi,
	\emph{Random polytopes: central limit theorems for
		intrinsic volumes},
	Proceedings of the American Mathematical Society
	\textbf{146} (2018), 3063--3071.
	
	\bibitem{ThaleWinter2026}
	C.~Th\"ale and S.~Winter,
	\emph{Floating body asymptotics via fractal strings},
	preprint (2026),
	\href{https://arxiv.org/abs/2611.16052}{arXiv:2611.16052}.
	
	\bibitem{TrauthweinYukich2026}
	T.~Trauthwein and J.~E.~Yukich,
	\emph{Second-order Poincar\'e inequalities and
		localization on the Poisson space},
	preprint (2026),
	\href{https://arxiv.org/abs/2605.23292}{arXiv:2605.23292}.
	
	\bibitem{TurchiWespi2018}
	N.~Turchi and F.~Wespi,
	\emph{Limit theorems for random polytopes with vertices
		on convex surfaces},
	Advances in Applied Probability \textbf{50}
	(2018), 1227--1245.
	
	\bibitem{Vervaat1969}
	W.~Vervaat,
	\emph{Upper bounds for the distance in total variation
		between the binomial or negative binomial and the
		Poisson distribution},
	Statistica Neerlandica \textbf{23} (1969), 79--86.
	
	\bibitem{Vu2005}
	V.~H.~Vu,
	\emph{Sharp concentration of random polytopes},
	Geometric and Functional Analysis \textbf{15}
	(2005), 1284--1318.
	
	\bibitem{Vu2006}
	V.~H.~Vu,
	\emph{Central limit theorems for random polytopes
		in a smooth convex set},
	Advances in Mathematics \textbf{207} (2006), 221--243.

\end{thebibliography}
\end{document}